\documentclass[12pt,a4paper]{article}

\usepackage{amsmath,amssymb,amsthm,mathtools}
\usepackage{microtype}
\usepackage{booktabs}
\usepackage[margin=2.5cm]{geometry}
\usepackage[numbers,sort&compress]{natbib}
\usepackage[hypertexnames=false,colorlinks=true,allcolors=black]{hyperref}
\usepackage[capitalise,noabbrev]{cleveref}

\usepackage{easy-todo}
\usepackage{orcidlink}

\theoremstyle{plain}
\newtheorem{theorem}{Theorem}[section]
\newtheorem{lemma}[theorem]{Lemma}
\newtheorem{proposition}[theorem]{Proposition}

\newtheorem{conjecture}[theorem]{Conjecture}
\theoremstyle{definition}
\newtheorem{definition}[theorem]{Definition}
\theoremstyle{remark}
\newtheorem{remark}[theorem]{Remark}
\crefname{conjecture}{Conjecture}{Conjectures}

\newcommand{\R}{\mathbb{R}}
\newcommand{\Sph}{\mathbb S^{N-1}}
\providecommand{\CO}{\mathbb{C}}
\providecommand{\abs}[1]{\left\lvert #1\right\rvert}
\providecommand{\decl}{:=}
\providecommand{\RN}{\R^N}

\title{Entire solutions of semilinear biharmonic equations\\ without conditions at infinity}
\author{Lorenzo D'Ambrosio\thanks{Dipartimento di Scienze Matematiche, Informatiche e Fisiche, Universit\`a degli Studi di Udine, Via delle Scienze 206, I-33100 Udine, Italy. Member of INdAM-GNAMPA. \orcidlink{0000-0003-0677-056X} Email: \href{mailto:lorenzo.dambrosio@uniud.it}{\texttt{lorenzo.dambrosio@uniud.it}}.}
\and Enzo Mitidieri\thanks{Dipartimento di Matematica, Informatica e Geoscienze, Universit\`a degli Studi di Trieste, Via A. Valerio 12/1, I-34127 Trieste, Italy. \orcidlink{0000-0001-5042-9401} Email: \href{mailto:mitidier@icloud.com}{\texttt{mitidier@icloud.com}}.}}
\date{11 December 2026}
\begin{document}
\maketitle

\begin{abstract}
We prove that, for every $N\ge1$ and $q>1$, every distributional solution $u\in L^{q+1}_{\mathrm{loc}}(\R^N)$ of $\Delta^2u+|u|^{q-1}u=0$ in $\R^N$ vanishes, with no assumption on its sign, on its symmetry or on its behaviour at infinity. Thus the Sobolev exponent $(N+4)/(N-4)$, up to which nonexistence follows from the work of Bernis (1989), is not critical: coercive biharmonic equations have no critical exponent. The same conclusion holds for classical solutions of $\Delta^2u+f(u)=0$, for a class of nonlinearities $f$ which contains the odd powers $|t|^{q-1}t$, $q>1$, and their sums, and, under a semiconvexity condition on $f$, for distributional solutions. The proof combines local energy estimates with a weighted Rellich identity for a singular vector field. The results extend to gradient systems, and in particular to complex-valued solutions; as a consequence, the associated defocusing fourth-order Schr\"odinger equation has no nontrivial standing waves of nonnegative frequency.
\end{abstract}



\medskip

\tableofcontents

\section{Introduction and main results}\label{sec:introduction}
Liouville theorems often require solutions to be bounded, to decay at infinity or to have finite energy. For coercive equations such as $\Delta u=|u|^{q-1}u$, however, the nonlinearity itself provides local control, and it is natural to ask whether this control alone rules out nontrivial entire solutions, whatever their behaviour at infinity.

For the fourth-order equation $\Delta^2u+|u|^{q-1}u=0$, Bernis~\cite{Bernis1989} proved nonexistence up to the Sobolev exponent $(N+4)/(N-4)$. Since this is the threshold of the embedding $H^2\subset L^{q+1}$, one may expect it to be critical. Our main result shows that it is not: for every $q>1$ and every $N\ge1$ the only solution is $u\equiv0$ (\cref{thm:complete,thm:distributional}). Hence, as at second order, coercive biharmonic equations have no critical exponent.

At second order the question has a long history. Keller~\cite{Keller1957} and Osserman~\cite{Osserman1957} showed that, if $f$ is positive, nondecreasing and grows fast enough at infinity, the inequality $\Delta u\ge f(u)$ has no entire solutions; their condition also yields universal local bounds, independent of the solution. Brezis~\cite{Brezis1984} treated the nonlinearity $|u|^{q-1}u$, which changes sign, and proved that if $q>1$ and $u\in L^q_{\mathrm{loc}}(\R^N)$ is a distributional solution of
$$
\Delta u=|u|^{q-1}u\qquad\text{in }\R^N,
$$
then $u=0$ almost everywhere, in every dimension and with no condition on the sign of $u$ or on its behaviour at infinity. His proof relies on Kato's inequality~\cite{Kato1972} and on a barrier construction, two second-order tools tied to the maximum principle.

The sign of the operator relative to the nonlinearity matters. 
Besides the coercive equation $\Delta u=|u|^{q-1}u$ there is the anti-coercive one $-\Delta u=|u|^{q-1}u$ (or the inequality $-\Delta u\ge|u|^q$), for which critical exponents do appear and nonexistence holds only below them. The nonlinear capacity method was introduced by Pohozaev and the second author in~\cite{MitidieriPohozaev1998,MitidieriPohozaev1999}; in~\cite{MitidieriPohozaev2001} they treated both cases with this method and stressed the distinction. Serrin and Zou~\cite{SerrinZou2002} studied the anti-coercive problem for quasilinear operators, and in their Cauchy--Liouville and universal boundedness theorems the critical exponents play a decisive role.

Farina and Serrin~\cite{FarinaSerrin2011a,FarinaSerrin2011b} introduced the class of \emph{completely coercive} equations and proved that, for a large family of quasilinear operators, entire solutions vanish without any assumption at infinity. In~\cite{DM2012} we extended Kato's inequality to a wide class of quasilinear operators, possibly degenerate, and we obtained reduction principles and Brezis-type theorems; see also~\cite{DM2010,DFMS2013,DM2018}. All these results combine universal local estimates, obtained by testing the equation, with an argument at infinity.

\subsubsection*{The fourth-order problem}
We consider a coercive semilinear equation of fourth order, whose prototype is
\begin{equation}\label{eq:prototype}
\Delta^2u+|u|^{q-1}u=0\qquad\text{in }\R^N,
\end{equation}
where $q>1$ and $N\ge1$; more general nonlinearities are treated below. Equations of this type also arise in applications, for instance in the study of suspension bridges; see the book by Gazzola~\cite{Gazzola2015} and the papers by Gazzola and Pavani~\cite{GazzolaPavani2011,GazzolaPavani2013}. In~\cite[Section~3.2]{GazzolaPavani2011} the Liouville theorem of~\cite{DM2022} for the Sobolev exponent, then available as a preprint, is used to describe the radial solutions of \eqref{eq:prototype}. One dimensional fourth-order equations appear also in models of pattern formation, see the seminal book by Peletier and Troy~\cite{PeletierTroy2001}. 
The anti-coercive equation $\Delta^2u=|u|^{q-1}u$ is a different problem: there Liouville theorems hold only below critical exponents and under additional assumptions on the solutions. For instance, Wei and Xu~\cite{WeiXu1999} classified the positive solutions for $1<q\le(N+4)/(N-4)$, and D\'avila, Dupaigne, Wang and Wei~\cite{DDWW2014} classified the solutions of finite Morse index, positive or sign-changing, for every $q>1$.

We look for solutions of \eqref{eq:prototype} without global conditions, either at infinity or on the sign. At fourth order the maximum principle is lost (see~\cite{GGS2010} for positivity questions for polyharmonic operators), and Brezis's proof cannot be used directly. Kato's inequality holds also for quasilinear operators~\cite{DM2012}, but no fourth-order analogue can give the same reduction to nonnegative solutions. Indeed, the function $u=1-x_1^4/24$ changes sign and satisfies $-\Delta^2u=1\ge|u|^{q-1}u$, so already the inequality $-\Delta^2u\ge|u|^{q-1}u$ has sign-changing entire solutions, whereas every solution of its second-order analogue $\Delta u\ge|u|^{q-1}u$ is nonpositive. Since positivity and comparison arguments are not available, we work with integral identities derived from the equation.

More precisely, Bernis~\cite{Bernis1989} proved that every solution $u\in H^2_{\mathrm{loc}}\cap L^{q+1}_{\mathrm{loc}}$ of \eqref{eq:prototype} vanishes when $1<q\le(N+4)/(N-4)$, and for every $q>1$ if $N\le4$. Below the Sobolev exponent the local energy estimates are enough: they give $\int_{B_R}|u|^{q+1}\le CR^{N-4(q+1)/(q-1)}$, with a negative power of $R$. At the Sobolev exponent the power is zero and a further argument is needed, while above it scaling gives no vanishing. This is where the question of a critical exponent for higher-order coercive equations arises.

A first answer was given in~\cite{DM2022}. By Theorem~1.5 there, distributional solutions $u\in L^{q+1}_{\mathrm{loc}}(\R^N)$ of \eqref{eq:prototype} vanish for $N\le7$ and every $q>1$, 
and, when $N\ge8$, for $1<q\le q_N$, where
\begin{equation}\label{eq:threshold}
q_N\decl \frac{N^2+2N-28+4\sqrt{2N^2-2N+4}}{N^2-10N+20}.
\end{equation}
The threshold $q_N$ lies well above $(N+4)/(N-4)$. So the Sobolev exponent is not the true barrier.

In this paper we remove the restriction $q\le q_N$ of~\cite[Theorem~1.5]{DM2022}, in the same class $L^{q+1}_{\mathrm{loc}}$, and we do so for a class of nonlinearities larger than the pure power.

\subsubsection*{Solutions of one sign}
For solutions of one sign the problem is much simpler, for every $m\ge1$. If $q>1$ and $u\in L^q_{\mathrm{loc}}(\mathbb R^N)$ is a distributional solution of $(-\Delta)^mu+|u|^{q-1}u=0$ in $\R^N$ which has one sign almost everywhere, then $u=0$ almost everywhere. For $m=2$ this is \cite[Theorem~1.4 and Section~3]{DM2022}, and the proof for general $m$ is the same. Indeed, by oddness we may assume $u\ge0$. 
Then $v\decl-u\le0$ solves the anti-coercive equation $(-\Delta)^mv=|v|^q$, and the nonlinear capacity method \cite{MitidieriPohozaev1998,MitidieriPohozaev1999,MitidieriPohozaev2001} gives at once an a priori estimate on $v$. If $N\le2m$, this estimate alone gives $v=0$. If $N>2m$, it allows us to represent $v$ by the representation theorems that we developed with Caristi \cite{CDM2008}, and the representation gives $v\ge0$. Hence $u=0$.

Representation formulae for anti-coercive problems had already been used to derive Liouville theorems for the corresponding coercive equations in our joint work with Pohozaev \cite[Theorem~2.20]{dammitpoh}, at second order (with $a\equiv-1$ in the notation used there). Earlier representation inequalities and positivity results for polyharmonic operators appear in \cite[Theorem~2 and formulas~(11)--(12)]{MitidieriPohozaev2003}.

For $m=2$ one may instead prescribe the sign of other quantities, such as $\Delta u$ or $u\Delta u$. Also in these cases every classical solution vanishes \cite[Theorem~7.4]{DM2022}, and the result under a sign condition on $\Delta u$ holds also for the polyharmonic equation \cite[Section~7.2]{DM2022}. With $v=\Delta u$, equation \eqref{eq:prototype} becomes the system $\Delta u=v$, $-\Delta v=|u|^{q-1}u$. Bidaut-V\'eron, Garc\'{\i}a-Huidobro and Yarur~\cite{BVGHY2013} studied systems of this type, also with quasilinear operators, for solutions with $u\ge0$ and $v\ge0$. They proved Keller--Osserman estimates without using comparison principles, and they showed that for $q>1$ there are no nontrivial entire solutions of this kind.

When $u$ changes sign, so does the source $|u|^{q-1}u$, and the positivity of the kernel no longer yields a sign comparison.

\subsubsection*{The results of this paper}
We consider
\begin{equation}\label{eq:problem}
\Delta^2u+f(u)=0\qquad\text{in }\R^N,
\end{equation}
where $f\in C(\R)$ and, for some $q>1$ and some $c_f>0$,
\begin{equation}\label{eq:f1}
tf(t)\ge c_f|t|^{q+1}\qquad(t\in\R).\tag{$f_1$}
\end{equation}
Let $F(t)\decl \int_0^tf(s)\,ds$. Integrating \eqref{eq:f1} we get
\begin{equation}\label{eq:Flower}
F(t)\ge\frac{c_f}{q+1}|t|^{q+1}\ge0\qquad(t\in\R).
\end{equation}

For instance, \eqref{eq:f1} holds with $c_f=1$ for $f(t)=|t|^{q-1}t$, for $f(t)=|t|^{q-1}t+|t|^{\gamma-1}t$ with $\gamma>0$, and for $f(t)=|t|^{q-1}t\,e^{t^2}$. More generally, it holds for every finite sum of odd power functions
$$
f(t)=\sum_{j=0}^{m} a_j |t|^{\gamma_j-1}t,
\qquad 0<\gamma_0<\cdots<\gamma_m,\quad \gamma_m>1,\quad a_m>0,
$$
provided $f(t)>0$ for every $t>0$, with $q=\gamma_m$ and some $c_f>0$. In particular, the coefficients $a_j$ need not all be positive. A further example, which is not monotone, is $f(t)=\sin(t)-t/100+t^3/30$; here \eqref{eq:f1} holds with $q=3$ and $c_f<1$.

Some of our arguments also use the upper bound
\begin{equation}\label{eq:f2}
F(t)\le C_F\,tf(t)\qquad(t\in\R)\tag{$f_2$}
\end{equation}
for some constant $C_F$. It is easy to see that it holds with $C_F=1$ whenever $f$ is nondecreasing since then $F(t)=\int_0^tf\le tf(t)$ for $t>0$ and $F(t)=\int_t^0(-f)\le|t|(-f(t))=tf(t)$ for $t<0$. For the power $f(t)=|t|^{q-1}t$ it holds with equality and $C_F=1/(q+1)$. It is easy to verify that all the examples above satisfy \eqref{eq:f2}.

The first result concerns classical solutions.

\begin{theorem}[Nonexistence of classical solutions]\label{thm:complete}
Let $N\ge1$, and let $f\in C(\R)$ satisfy \eqref{eq:f1} and \eqref{eq:f2} for some $q>1$, $c_f>0$ and $C_F$. Every real-valued classical solution $u\in C^4(\R^N)$ of \eqref{eq:problem} is identically zero. 

In particular, for every $q>1$ and every $N$, the only classical solution of $\Delta^2u+|u|^{q-1}u=0$ in $\R^N$ is $u\equiv0$.
\end{theorem}

For distributional solutions we also use the following condition:
\begin{equation}\label{eq:f3}
\text{there is }\lambda\ge0\text{ such that }t\mapsto f(t)+\lambda t\text{ is nondecreasing on }\R.\tag{$f_3$}
\end{equation}
If $f$ is nondecreasing, \eqref{eq:f3} holds with $\lambda=0$. More generally, it holds whenever $f\in C^1(\R)$ and $f'$ is bounded from below, as for $f(t)=\sin(t)-t/100+t^3/30$, with $\lambda=101/100$. All the examples above satisfy \eqref{eq:f3}.

The relations among \eqref{eq:f1}, \eqref{eq:f2} and \eqref{eq:f3} are discussed in \cref{rem:hypotheses}. In particular, \eqref{eq:f1} does not imply \eqref{eq:f2}, and \eqref{eq:f2} and \eqref{eq:f3} are independent, even under \eqref{eq:f1}.

Under the additional condition \eqref{eq:f3}, the conclusion also holds for distributional solutions in the following local integrability class.
\begin{theorem}[Nonexistence of distributional solutions]\label{thm:distributional}
Let $N\ge1$, and let $f\in C(\R)$ satisfy \eqref{eq:f1} and \eqref{eq:f3} for some $q>1$, $c_f>0$ and $\lambda\ge0$. If $\lambda>0$, assume also that $f$ satisfies \eqref{eq:f2} for some $C_F$. Let $u\in L^1_{\mathrm{loc}}(\R^N)$ be real valued, with $f(u)\in L^{(q+1)/q}_{\mathrm{loc}}(\R^N)$. If
$$
\Delta^2u+f(u)=0\qquad\text{in }\mathcal D'(\R^N),
$$
then $u=0$ almost everywhere.

In particular, the conclusion holds if $f$ is nondecreasing and satisfies \eqref{eq:f1}.

Hence, for every $q>1$, every distributional solution $u\in L^{q+1}_{\mathrm{loc}}(\R^N)$ of $\Delta^2u+|u|^{q-1}u=0$ in $\R^N$ vanishes almost everywhere.
\end{theorem}
In \cref{thm:distributional} the only assumption on $u$ is the local integrability $f(u)\in L^{(q+1)/q}_{\mathrm{loc}}(\R^N)$. Since $|f(t)|\ge c_f|t|^q$ by \eqref{eq:f1}, it implies $u\in L^{q+1}_{\mathrm{loc}}(\R^N)$, and the two conditions are equivalent if $|f(t)|\le C(1+|t|^q)$, as for the pure power.

If $f\in C^1(\R)$ is nondecreasing, every solution of \eqref{eq:problem} is stable, since the linearised operator $\Delta^2+f'(u)$ is nonnegative. The Liouville theorems for stable solutions of Wei and Ye~\cite{WeiYe2013}, of Cowan~\cite{Cowan2013} and of~\cite{DDWW2014} concern the anti-coercive equation $\Delta^2u=|u|^{q-1}u$, where stability is a genuine restriction, and give no information here. The same happens at second order. Stable solutions of $-\Delta u=f(u)$, with $f\ge0$, which are bounded below are constant if $N\le10$, and this is false in general if $N\ge11$~\cite{DupaigneFarina2022}. For the coercive equation $-\Delta u+|u|^{q-1}u=0$, instead, neither stability nor a restriction on $N$ is needed~\cite{Brezis1984}.
\medskip

\emph{Systems and complex-valued solutions.} The method uses only integral identities, and these hold also for systems, by summing over the components. Hence all the results extend to gradient systems $\Delta^2u+\nabla G(u)=0$, with $u:\R^N\to\R^M$ (\cref{teo:systems,teo:sysdistributional}), and in particular to complex-valued solutions, since $\mathbb C^m$ can be identified with $\R^{2m}$.
This extension is not a formality: the components of a solution solve a coupled system, and at second order the reduction to a scalar problem goes through Kato's inequality for $|u|$, which has no fourth-order analogue (Section~\ref{sec:complexmotivation}). For second-order gradient systems with the opposite sign, including Schr\"odinger-type systems, Liouville theorems for nonnegative bounded solutions were proved by Quittner and Souplet~\cite{QuittnerSouplet2025}, also by means of Pohozaev-type identities.
One consequence concerns the fourth-order Schr\"odinger equation $i\psi_t+\Delta^2\psi+|\psi|^{q-1}\psi=0$: for every $q>1$, every $N$ and every $\omega\ge0$, the only standing wave $e^{-i\omega t}u(x)$ with $u\in C^4(\R^N;\mathbb C)$, or with $u\in L^{q+1}_{\mathrm{loc}}(\R^N;\mathbb C)$ in the distributional sense, is zero (\cref{rem:cxstanding}). As far as we know, the available nonexistence results for this defocusing equation, based on scattering theory or on virial identities, assume finite mass or energy, or decay of the profile. Coupled systems of such equations, with nonnegative coupling, are treated in \cref{rem:syscoupled}, and Section~\ref{sec:complexmotivation} gives more details and the motivation coming from fourth-order Schr\"odinger equations.

\subsubsection*{The method}
For classical solutions of arbitrary sign the proof has four steps.

\emph{Local estimates.} As in~\cite[Section~6.1]{DM2022}, we test $\Delta^2u+f(u)=0$ with $u\varphi_R^k$, where $\varphi_R$ is the cutoff function \eqref{eq:cutoffdef} and $k$ is large. Interpolation and H\"older's inequality absorb the lower-order terms and give
$$
\int_{B_R}\! uf(u)\le CR^{N-\frac{8}{q-1}-4},\quad
\int_{B_R}\!|D^ju|^2\le CR^{N-\frac{8}{q-1}-2j}\quad(j=0,1,2),
$$
with $C$ depending only on $N$, $q$ and $c_f$; only \eqref{eq:f1} is used here. For $N\le4$ these estimates already force $u=0$ for every $q>1$, while in higher dimensions they give vanishing only for part of the range of exponents.

\emph{Weighted integrability.} The weight $|x|^{4-N}$ is bounded by $R^{4-N}$ on the annulus $A_R$, so the local estimates show that $A_R$ contributes $O(R^{-8/(q-1)})$; near the origin $u$ is $C^2$ and the weight is integrable. A dyadic decomposition then gives
$$
\int_{\R^N}\Bigl(|x|^{4-N}\bigl(uf(u)+|D^2u|^2\bigr)+|x|^{2-N}|\nabla u|^2\Bigr)dx<\infty
$$
for every classical solution when $N>4$. This integrability is a consequence of the equation, not an assumption.

\emph{The Rellich identity.} Testing the equation with $x\cdot\nabla u$ gives integral identities which go back to Rellich~\cite{Rellich1940} and Pohozaev~\cite{Pohozaev1965}; for polyharmonic operators see Pucci and Serrin~\cite{PucciSerrin1986}, the second author \cite{Mitidieri1993} and van der Vorst~\cite{vanderVorst1992}. Combined with local estimates, identities of this type are also used to prove Liouville theorems for anti-coercive problems. For instance, Souplet~\cite{Souplet2009} used a Rellich--Pohozaev identity, together with integral estimates on balls and other arguments, to prove the Lane--Emden conjecture in dimension four. We use the local Rellich identity (a special case of~\cite[Corollary~2.1]{Mitidieri1993}, see also~\cite{Mitidieri1996})
\begin{equation*}
\int_\Omega\left[
2\Delta u\sum_{i,j}(\partial_iX_j)\partial_{ij}u
+\Delta u\,\Delta X\cdot\nabla u
-(\operatorname{div}X)\left(\frac12|\Delta u|^2+F(u)\right)
\right]dx=0,
\end{equation*}
where $X$ is any compactly supported vector field. We need it for the field
$$ X_0(x)\decl x|x|^{4-N}, $$
which is singular at the origin and not compactly supported. We therefore apply the identity to $X_0$ multiplied by two cutoff functions, one near the origin and one near infinity. The weighted integrability allows us to remove the cutoffs in the limit, \eqref{eq:f2} makes $\int|x|^{4-N}F(u)$ finite, and we obtain the global weighted Rellich identity
$$
2(N-4)\mathcal J+4\int_{\R^N}|x|^{4-N}F(u)\,dx=0,
$$
where $\mathcal J$ is the mixed Hessian integral 
\begin{equation*}
\mathcal J\decl\int_{\R^N}|x|^{4-N}\Delta u
\left(\partial_{rr}u+\frac2{|x|}\partial_ru\right)dx.
\end{equation*}
 The second term is nonnegative by \eqref{eq:Flower}.

\emph{Cylinder positivity.} In the variables $t\decl \log|x|$, $\theta\decl x/|x|$, with $V(t,\theta)\decl u(e^t\theta)$, the integral $\mathcal J$ becomes
$$
\mathcal J=\int_{\R\times\Sph}\bigl(|V_{tt}|^2+(N-2)|V_t|^2+|\nabla_{\Sph}V_t|^2\bigr)\,dt\,d\theta ,
$$
so that $\mathcal J\ge0$ (\cref{lem:cylinder}), and the global weighted Rellich identity gives $F(u)=0$ almost everywhere, hence $u=0$. The method works also at second order, where the quadratic part of the identity is $|\partial_ru|^2$ and its sign is evident (\cref{rem:secondorder}). At fourth order, instead, the sign of $\mathcal J$ is far from evident, and establishing it is one of the main difficulties.

\emph{Distributional solutions.} In \cref{sec:distributional} we first prove $H^2_{\mathrm{loc}}$ regularity and then stationarity under inner variations, which yields the local Rellich identity. This is where \eqref{eq:f3} enters: it makes $F(t)+\lambda t^2/2$ convex, and on small balls the quadratic term is absorbed by the energy. By \cref{prop:weighted}, almost every point is an admissible centre for the singular multiplier, and the argument above applies.

\medskip

The method differs from that of~\cite{DM2022} in the choice of the multiplier. There we tested the equation with $u|x|^{\alpha-N}$. For $\alpha=4$ the resulting quadratic form $\int\Delta u\,\Delta(u|x|^{4-N})$ is nonnegative for $N=5,6,7$ but not for $N\ge8$, as shown by Maz'ya~\cite{Mazya1979} (see also~\cite{Mazya2002} and~\cite[Section~5]{DM2022}), so for $N\ge8$ we had to take $\alpha>4$, and this led to the condition $q\le q_N$. The Rellich multiplier $X_0\cdot\nabla u$ carries the same weight $|x|^{4-N}$, but the terms in $|x|^{4-N}|\Delta u|^2$ cancel exactly, and what remains, $\mathcal J$, is a sum of squares in every dimension. The local estimates give the weighted integrability for every $q>1$, and the positivity of $\mathcal J$ requires no condition on $q$.

The local Rellich identity is used only once, with the field $X_0$ on the whole space. The same identity, with the field $x$ localised in balls, gives the monotonicity formulas for stationary biharmonic maps~\cite{CWY1999} and for the equation $\Delta^2u=|u|^{q-1}u$ with $q>(N+4)/(N-4)$~\cite{DDWW2014}. For $(-\Delta)^mu=|u|^{q-1}u$ with $m\ge3$, monotonicity formulas in suitable ranges of $q$ were obtained by Luo, Wei and Zou~\cite{LuoWeiZou2022}. Here we need no monotone quantity, no blow-down argument and no classification of homogeneous solutions.

\medskip 

The paper is organised as follows. Section~\ref{sec:energy} introduces the notation and the cutoff functions, establishes the local energy estimates, and derives weighted integrability. In Section~\ref{sec:completeRellich} we prove the global weighted Rellich identity \eqref{eq:decisiveRellich} and the positivity of the mixed Hessian integral on the logarithmic cylinder, and we deduce \cref{thm:complete}. In Section~\ref{sec:distributional} we prove \cref{thm:distributional}, we explain where the proof uses the hypotheses, and we discuss the relations among \eqref{eq:f1}, \eqref{eq:f2} and \eqref{eq:f3}. Finally, in Section~\ref{sec:complex} we extend the results to gradient systems, and in particular to complex-valued solutions, and we discuss the standing waves of fourth-order Schr\"odinger equations and systems.

\subsubsection*{Open problems}
\cref{thm:complete} and the second-order theory suggest the following statement for every order, which we formulate for classical solutions.
\begin{conjecture}\label{conj:polyharmonic}
For every integer $m\ge1$, every exponent $q>1$ and every dimension $N\ge1$, the only real-valued solution $u\in C^{2m}(\R^N)$ of
\begin{equation}\label{eq:polyharmonicconjecture}
(-\Delta)^m u+|u|^{q-1} u=0\qquad\text{in }\R^N
\end{equation}
is $u\equiv0$, without any sign, growth or integrability assumption at infinity.
\end{conjecture}
The restriction $q>1$ cannot be removed. For $q=1$ the linear equation $(-\Delta)^mu+u=0$, already for $N=1$, has the nontrivial real solutions $u(x)=\mathrm{Re}\,e^{\mu x}$ with $\mu^{2m}=(-1)^{m+1}$. For instance, for $m=2$ the function $u(x)=e^{x/\sqrt2}\cos(x/\sqrt2)$ solves $u''''+u=0$. Since $u(x)=v(x_1)$ solves the equation in $\R^N$ whenever $v$ solves it in $\R$, nontrivial solutions exist in every dimension.

If true, \cref{conj:polyharmonic} would extend the second-order picture to every order. \cref{thm:complete} proves it for $m=2$. By~\cite[Corollary~1.1 and Remark~1.1]{Bernis1989}, it holds when $N\le2m$, and when $N>2m$ and $q\le(N+2m)/(N-2m)$. For $m\ge3$, $N>2m$ and $q>(N+2m)/(N-2m)$ it remains open for solutions which change sign, although we believe that it holds for every $m\ge3$. The fundamental solutions and the fields $x|x|^{2m-N}$ are explicit, but this alone does not give the positivity of the quadratic expression which replaces $\mathcal J$ on the cylinder. The multiplier $u|x|^{2m-N}$ is even more restrictive at higher order, since $(-\Delta)^m$ is positive with the weight $|x|^{2m-N}$ only for $N=5,6,7$ when $m=2$, and only for $N=2m+1,2m+2$ when $m\ge3$; see~\cite[p.~481]{Mazya2002}.

We do not know whether \cref{thm:complete} holds under \eqref{eq:f1} alone. In the proof, \eqref{eq:f2} is used only to show that $\int_{\R^N}|x|^{4-N}F(u)\,dx$ is finite: when the outer cutoff is removed in the proof of \cref{lem:weightedRellich}, the term $-(\nabla\eta\cdot X_0)F(u)$ on the annulus $A_R$ is nonnegative, so it cannot be dropped, and its integral must tend to zero.

Another question is whether \cref{thm:distributional} extends to the minimal class $L^q_{\mathrm{loc}}$, or to nonlinearities which satisfy \eqref{eq:f1} and \eqref{eq:f2} but not \eqref{eq:f3}. The present proof needs local energy regularity and, for inner stationarity, condition \eqref{eq:f3}; see \cref{dist:rem:minimal}.

Related questions concern non-variational systems, quasilinear fourth-order operators, and operators on the Heisenberg group or on Carnot groups. At second order these settings were treated through the Kato inequality of~\cite{DM2012}, which reduces the problem to nonnegative solutions. Our argument needs no such reduction, but it relies on the Euclidean structure of the field $X_0$ and of the cylinder coordinates. We believe that an approach based on integral identities can be used also in degenerate settings, such as the Heisenberg group. Indeed, on $\mathbb H^1$ Catino, Li, Monticelli and Roncoroni~\cite{CLMR2025} recently classified the positive solutions of the anti-coercive critical equation $-\Delta_{\mathbb H}u=u^3$ with no condition on their energy or on their behaviour at infinity, combining a classical differential identity with integral estimates.

\section{Local estimates and weighted integrability}\label{sec:energy}

Throughout the paper, for $z\in\R^N$ and $R>0$ we set $B_R(z)\decl\{x\in\R^N:|x-z|<R\}$ and $A_R(z)\decl B_{2R}(z)\setminus B_R(z)$, and we write $B_R\decl B_R(0)$ and $A_R\decl A_R(0)$. Constants denoted by $C$ may change from line to line; when uniformity matters we say what they depend on.

We fix once and for all a nonincreasing function $\varphi_1\in C^\infty([0,+\infty))$ with $\varphi_1=1$ on $[0,1]$ and $\varphi_1=0$ on $[2,+\infty)$, and for $R>0$ we set
\begin{equation}\label{eq:cutoffdef}
\varphi_R(x)\decl\varphi_1\Big(\frac{|x|}R\Big),\qquad x\in\R^N.
\end{equation}
Then $\varphi_R\in C^\infty_c(\R^N)$, $0\le\varphi_R\le1$, $\varphi_R=1$ on $B_R$, $\varphi_R=0$ outside $B_{2R}$, and the derivatives of $\varphi_R$ are supported in $\overline{A_R}$. Since $\varphi_1$ is nonincreasing, $\varphi_R(x)$ is nondecreasing in $R$. Moreover there is a constant $c_0$, depending only on $\varphi_1$ and $N$, such that
\begin{equation}\label{eq:cutoff}
|\nabla\varphi_R|\le\frac{c_0}R,\qquad |D^2\varphi_R|+|\Delta\varphi_R|\le\frac{c_0}{R^2}.
\end{equation}
Since $\Delta\varphi_R^k=k\varphi_R^{k-1}\Delta\varphi_R+k(k-1)\varphi_R^{k-2}|\nabla\varphi_R|^2$, for every integer $k\ge2$ we have
\begin{equation}\label{eq:cutoffPowers}
|\nabla\varphi_R^k|\le\frac{kc_0}R\,\varphi_R^{k-1},\qquad |\Delta\varphi_R^k|\le\frac{k^2(c_0+c_0^2)}{R^2}\,\varphi_R^{k-2}.
\end{equation}
The translates $\varphi_R(\cdot-z)$, $z\in\R^N$, satisfy the same bounds.

The next two inequalities are elementary and use no equation.

\begin{lemma}[Gradient interpolation]\label{lem:gradient}
Let $\Omega\subset\R^N$ be open, let $u\in H^2_{\mathrm{loc}}(\Omega)$ be real valued, and let $\phi\in C^1_c(\Omega)$ be nonnegative. For every $k\ge4$ and every $\tau>0$,
\begin{equation}\label{eq:gradientWeighted}
\int\phi^{k-2}|\nabla u|^2\le\tau^2\int\phi^k|\Delta u|^2+\frac1{\tau^2}\int_{\operatorname{supp}\phi}\phi^{k-4}u^2+(k-2)^2\int_{\operatorname{supp}\phi}\phi^{k-4}|\nabla\phi|^2u^2 .
\end{equation}
In particular there is a constant $C$, depending only on $\varphi_1$ and $N$, such that for every $u\in H^2_{\mathrm{loc}}(\R^N)$, every $z\in\R^N$ and every $R>0$
\begin{equation}\label{eq:unweightedGradient}
\int_{B_R(z)}|\nabla u|^2\le C\left(R^{-2}\int_{B_{2R}(z)}u^2+R^2\int_{B_{2R}(z)}|\Delta u|^2\right).
\end{equation}
\end{lemma}
\begin{proof}
Since $\phi^{k-2}\in C^1_c(\Omega)$, an integration by parts gives
\begin{equation}\label{eq:gradientFirst}
\int\phi^{k-2}|\nabla u|^2=-\int\phi^{k-2}u\,\Delta u-(k-2)\int\phi^{k-3}u\,\nabla\phi\cdot\nabla u .
\end{equation}
By Young's inequality,
$$\Big|\int\phi^{k-2}u\,\Delta u\Big|\le\int\big(\phi^{k/2}|\Delta u|\big)\big(\phi^{k/2-2}|u|\big)\le\frac{\tau^2}2\int\phi^k|\Delta u|^2+\frac1{2\tau^2}\int_{\operatorname{supp}\phi}\phi^{k-4}u^2,$$
$$(k-2)\Big|\int\phi^{k-3}u\,\nabla\phi\cdot\nabla u\Big|\le\frac12\int\phi^{k-2}|\nabla u|^2+\frac{(k-2)^2}2\int_{\operatorname{supp}\phi}\phi^{k-4}|\nabla\phi|^2u^2 .$$
Absorbing the gradient term into the left-hand side of \eqref{eq:gradientFirst} we obtain \eqref{eq:gradientWeighted}. 

If $u\in H^2_{\mathrm{loc}}(\R^N)$, we take $k=4$, $\tau=R$ and $\phi=\varphi_R(\cdot-z)$; since $\phi=1$ on $B_R(z)$, \eqref{eq:cutoff} gives \eqref{eq:unweightedGradient}.
\end{proof}

\begin{lemma}[Hessian on balls]\label{lem:hessian}
Let $N\ge1$ and let $u\in H^2_{\mathrm{loc}}(\R^N)$ be real valued. Then, for every $z\in\R^N$ and every $R>0$,
\begin{equation}\label{eq:ballHessian}
\int_{B_R(z)}|D^2u|^2
\le C\int_{B_{2R}(z)}\Bigl(|\Delta u|^2+R^{-2}|\nabla u|^2
+R^{-4}u^2\Bigr),
\end{equation}
where $C$ depends only on $\varphi_1$ and $N$.
\end{lemma}
\begin{proof}
We use the identity
\begin{equation}\label{eq:hessianLaplacian}
\int_{\R^N}|D^2u|^2\,dx=\int_{\R^N}|\Delta u|^2\,dx\qquad for\ every\ \ u\in H^2(\R^N).
\end{equation}
Indeed, for $v\in C^\infty_c(\R^N)$ Plancherel's theorem gives
$$
\int|D^2v|^2=\sum_{i,j}\int|\partial_i\partial_j v|^2=
\sum_{i,j}\int\xi_i^2\xi_j^2|\hat v|^2=\int|\xi|^4|\hat v|^2=\int|\Delta v|^2,
$$
and \eqref{eq:hessianLaplacian} extends to $H^2(\R^N)$ by density, since both sides are continuous in $H^2$.

Let $\phi\decl\varphi_R(\cdot-z)$. Then $v=\phi u$ belongs to $H^2(\R^N)$, and \eqref{eq:hessianLaplacian} applies to it. Since $\phi=1$ on $B_R(z)$,
$$
\int_{B_R(z)}|D^2u|^2\le\int|D^2(\phi u)|^2=\int|\Delta(\phi u)|^2 =\int|\phi\Delta u+2\nabla\phi\cdot\nabla u+u\Delta\phi|^2,
$$
and by \eqref{eq:cutoff} the right-hand side is bounded by the right-hand side of \eqref{eq:ballHessian}.
\end{proof}

We follow the a priori estimates of~\cite[Section~6.1]{DM2022} and give the proof for a general $f$ satisfying \eqref{eq:f1}; the lower bound \eqref{eq:f1} is all that the estimates of this section require. The equation enters these estimates only through the identity obtained by testing it with the solution multiplied by a cutoff function. 
Since we need the estimates both for classical solutions and for the distributional solutions of \cref{sec:distributional}, we state them for the functions which satisfy this identity.

\begin{definition}[Local energy identity]\label{def:energy}
Let $f\in C(\R)$, and let $u\in H^2_{\mathrm{loc}}(\R^N)$ be real valued, with $uf(u)\in L^1_{\mathrm{loc}}(\R^N)$. 
We say that $u$ satisfies the \emph{local energy identity} if
\begin{equation}\label{eq:energyTest}
\int_{\R^N}\Delta u\,\Delta(u\phi)\,dx+\int_{\R^N}uf(u)\,\phi\,dx=0\qquad for\ every\ \ \phi\in C^\infty_c(\R^N).
\end{equation}
\end{definition}
Every classical solution $u\in C^4(\R^N)$ of \eqref{eq:problem} satisfies the local energy identity. Moreover, if $u$ satisfies the local energy identity, then so does every translate $u(\cdot+z)$, $z\in\R^N$.

\begin{proposition}[Local energy estimates]\label{prop:local}
Let $N\ge1$, and let $f\in C(\R)$ satisfy \eqref{eq:f1} for some $q>1$ and $c_f>0$. There is a constant $C$, depending only on $N$, $q$, $c_f$ and $\varphi_1$, such that the following holds. Let $u\in H^2_{\mathrm{loc}}(\R^N)$ be real valued, with $uf(u)\in L^1_{\mathrm{loc}}(\R^N)$, and satisfy the local energy identity \eqref{eq:energyTest}. Then, for every $z\in\R^N$ and every $R>0$,
\begin{equation}\label{eq:apriori}
\int_{B_R(z)}\left(|\Delta u|^2+|D^2u|^2+uf(u)\right)\,dx
\le C R^{N-\frac{4(q+1)}{q-1}},
\end{equation}
and
\begin{equation}\label{eq:localbounds}
\int_{B_R(z)}u^2\,dx\le CR^{N-\frac{8}{q-1}},\qquad
\int_{B_R(z)}|\nabla u|^2\,dx\le CR^{N-2-\frac{8}{q-1}}.
\end{equation}
In particular, these estimates hold for every classical solution $u\in C^4(\R^N)$ of \eqref{eq:problem}.
\end{proposition}
Since $uf(u)\ge c_f |u|^{q+1}$, the bound \eqref{eq:apriori} holds also for $\int_{B_R(z)}|u|^{q+1}$.

In the proofs of this section, and in Sections~\ref{sec:completeRellich}, \ref{sec:distributional} and~\ref{sec:complex}, we use the exponent
$$
a\decl\frac4{q-1},\qquad so\ that\qquad a(q+1)=2a+4,\qquad N-2a-4=N-\frac{4(q+1)}{q-1}.
$$
With this notation the right-hand side of \eqref{eq:apriori} is $CR^{N-2a-4}$, and the right-hand sides of \eqref{eq:localbounds} are $CR^{N-2a}$ and $CR^{N-2a-2}$.

\begin{remark}[Normalisation]\label{rem:normalisation}
Without loss of generality we may assume $c_f=1$ in \eqref{eq:f1}. Indeed, let $\vartheta\decl c_f^{1/(q-1)}$ and $f_\vartheta(s)\decl \vartheta f(s/\vartheta)$, so that $F_\vartheta(s)\decl \int_0^sf_\vartheta=\vartheta^2F(s/\vartheta)$. Then
$$
sf_\vartheta(s)=\vartheta^2\,\frac s\vartheta\,f\Bigl(\frac s\vartheta\Bigr)\ge c_f\vartheta^{1-q}|s|^{q+1}=|s|^{q+1},
\qquad
F_\vartheta(s)\le C_F\vartheta^2\,\frac s\vartheta\,f\Bigl(\frac s\vartheta\Bigr)=C_F\,sf_\vartheta(s),
$$
so $f_\vartheta$ satisfies \eqref{eq:f1} with $c_f=1$, and it satisfies \eqref{eq:f2}, with the same constant $C_F$, whenever $f$ does. Similarly, $f_\vartheta$ satisfies \eqref{eq:f3}, with the same $\lambda$, whenever $f$ does, since $f_\vartheta(s)+\lambda s=\vartheta\bigl(f(s/\vartheta)+\lambda s/\vartheta\bigr)$. Moreover, $u$ solves \eqref{eq:problem} if and only if $v=\vartheta u$ solves $\Delta^2v+f_\vartheta(v)=0$, since $\Delta^2v=\vartheta\Delta^2u=-\vartheta f(v/\vartheta)$. The same holds for the local energy identity \eqref{eq:energyTest}, since $vf_\vartheta(v)=\vartheta^2uf(u)$. Finally, $v=0$ almost everywhere if and only if $u=0$ almost everywhere. From now on we may take $c_f=1$. In particular, \eqref{eq:Flower} reads $F(t)\ge|t|^{q+1}/(q+1)$, and the constants below depend on $f$ only through $q$.
\end{remark}

\begin{proof}[Proof of \cref{prop:local}]
We take $c_f=1$. Since the local energy identity is invariant under translations, it is enough to prove the estimates for $z=0$.
Fix an integer
$$
k\ge\max\Bigl\{8,\ \frac{4(q+1)}{q-1}\Bigr\},
$$
and let $\varphi_R$ be the cutoff function \eqref{eq:cutoffdef}.

\textit{Step 1: testing the equation.} We take $\phi=\varphi_R^k$ in \eqref{eq:energyTest}. Since $\Delta(u\varphi_R^k)=\varphi_R^k\Delta u+2\nabla u\cdot\nabla\varphi_R^k+u\,\Delta\varphi_R^k$, we obtain
\begin{equation}\label{eq:energyIdentity}
\int|\Delta u|^2\varphi_R^k+\int uf(u)\varphi_R^k=-2\int\Delta u\,\nabla u\cdot\nabla\varphi_R^k-\int u\,\Delta u\,\Delta\varphi_R^k ,
\end{equation}
and $\int uf(u)\varphi_R^k\ge\int|u|^{q+1}\varphi_R^k\ge0$ by \eqref{eq:f1}. Splitting the powers of $\varphi_R$, using \eqref{eq:cutoffPowers} and applying Young's inequality to each term on the right-hand side of \eqref{eq:energyIdentity}, we get
$$
2\Bigl|\int\Delta u\,\nabla u\cdot\nabla\varphi_R^k\Bigr|
\le \frac{C}{R}\int\bigl(\varphi_R^{k/2}|\Delta u|\bigr)\bigl(\varphi_R^{(k-2)/2}|\nabla u|\bigr)
\le\frac14\int|\Delta u|^2\varphi_R^k+\frac{C}{R^2}\int|\nabla u|^2\varphi_R^{k-2},
$$
$$
\Bigl|\int u\,\Delta u\,\Delta\varphi_R^k\Bigr|
\le \frac{C}{R^2}\int\bigl(\varphi_R^{k/2}|\Delta u|\bigr)\bigl(\varphi_R^{(k-4)/2}|u|\bigr)
\le\frac14\int|\Delta u|^2\varphi_R^k+\frac{C}{R^4}\int u^2\varphi_R^{k-4}.
$$
Therefore
\begin{equation}\label{eq:energyFirst}
\frac12\int|\Delta u|^2\varphi_R^k+\int uf(u)\varphi_R^k\le \frac{C}{R^2}\int|\nabla u|^2\varphi_R^{k-2}
+\frac{C}{R^4}\int u^2\varphi_R^{k-4},
\end{equation}
for a suitable constant $C$ depending only on $k$ and $c_0$.

\textit{Step 2: the gradient term.} Let $C$ be the constant in front of the gradient term in \eqref{eq:energyFirst}. By \eqref{eq:gradientWeighted} with $\phi=\varphi_R$ and $\tau^2=R^2/(4C)$, and by \eqref{eq:cutoff}, we have
$$
\frac{C}{R^2}\int|\nabla u|^2\varphi_R^{k-2}\le\frac14\int|\Delta u|^2\varphi_R^k+\frac{C}{R^4}\int u^2\varphi_R^{k-4}.
$$
Inserting this inequality in \eqref{eq:energyFirst} we obtain
\begin{equation}\label{eq:energyAbsorb}
\int|\Delta u|^2\varphi_R^k+\int uf(u)\varphi_R^k\le \frac{C}{R^4}\int u^2\varphi_R^{k-4}.
\end{equation}

\textit{Step 3: H\"older's inequality.} We write $u^2\varphi_R^{k-4}=\bigl(u^2\varphi_R^{2k/(q+1)}\bigr)\,\varphi_R^{k(q-1)/(q+1)-4}$ and apply H\"older's inequality with exponents $(q+1)/2$ and $(q+1)/(q-1)$,
since $|u|^{q+1}\le uf(u)$, and the exponent $k-4(q+1)/(q-1)$ is nonnegative by the choice of $k$, we have
\begin{equation}\label{eq:holderEnergy}
\begin{aligned}
\int u^2\varphi_R^{k-4}
&\le \left(\int |u|^{q+1}\varphi_R^k\right)^{2/(q+1)}
\left(\int_{B_{2R}}\varphi_R^{k-4(q+1)/(q-1)}\right)^{(q-1)/(q+1)}\\
&\le C \left(\int uf(u)\varphi_R^k\right)^{2/(q+1)} R^{N(q-1)/(q+1)}.
\end{aligned}
\end{equation}
Relations \eqref{eq:energyAbsorb} and \eqref{eq:holderEnergy} yield
$$
\int uf(u)\varphi_R^k\le C\left(\int uf(u)\varphi_R^k\right)^{2/(q+1)} R^{N(q-1)/(q+1)-4},
$$
and hence $\int uf(u)\varphi_R^k\le CR^{N-4(q+1)/(q-1)}=CR^{N-2a-4}$. Using this bound in \eqref{eq:holderEnergy} and then in \eqref{eq:energyAbsorb}, we obtain $\int|\Delta u|^2\varphi_R^k\le CR^{N-2a-4}$. Since $\varphi_R=1$ on $B_R$, this proves the bounds for $|\Delta u|^2$ and $uf(u)$ in \eqref{eq:apriori}.

\textit{Step 4: the lower-order terms and the Hessian.} By H\"older's inequality, Step~3 and $|u|^{q+1}\le uf(u)$,
$$
\int_{B_R}u^2\le\Bigl(\int_{B_R}|u|^{q+1}\Bigr)^{2/(q+1)}|B_R|^{(q-1)/(q+1)}
\le CR^{\frac{2(N-2a-4)}{q+1}+\frac{N(q-1)}{q+1}}=CR^{N-2a}.
$$
By \eqref{eq:unweightedGradient} and the previous bounds with $R$ replaced by $2R$,
$$
\int_{B_R}|\nabla u|^2
\le C\left(R^{-2}\int_{B_{2R}}u^2+R^2\int_{B_{2R}}|\Delta u|^2\right)
\le CR^{N-2a-2}.
$$
This proves \eqref{eq:localbounds}. Finally, by \cref{lem:hessian} and the bounds already proved, with $R$ replaced by $2R$, we obtain
$$
\int_{B_R}|D^2u|^2\le C\int_{B_{2R}}\Bigl(|\Delta u|^2+R^{-2}|\nabla u|^2+R^{-4}u^2\Bigr)\le CR^{N-2a-4},
$$
which completes the proof of \eqref{eq:apriori}.
\end{proof}

In Section~\ref{sec:completeRellich} we use the vector field $x|x|^{4-N}$, which is singular at the origin, and its translates. 
We need the integrability of some weighted integrals in the whole space, that is, both at infinity and near the singular point. For a classical solution the singular point causes no difficulty since $u$, $\nabla u$ and $D^2u$ are locally bounded. 
For a function in $H^2_{\mathrm{loc}}$ the weighted integrals may diverge near some points. The next proposition shows that these integrals are finite for almost every choice of the centre.

\begin{definition}[Admissible centre]\label{def:admissible}
Let $N>4$, and let $u\in H^2_{\mathrm{loc}}(\R^N)$ with $uf(u)\in L^1_{\mathrm{loc}}(\R^N)$. We say that $z\in\R^N$ is an \emph{admissible centre} for $u$ if
\begin{equation}\label{eq:completeWeighted}
\int_{\R^N}\left[
|x-z|^{4-N}\bigl(|\Delta u|^2+|D^2u|^2+uf(u)\bigr)
+|x-z|^{2-N}|\nabla u|^2\right]dx<\infty.
\end{equation}
\end{definition}
\begin{proposition}[Weighted integrability]\label{prop:weighted}
Let $N>4$, let $f\in C(\R)$ satisfy \eqref{eq:f1} for some $q>1$, and let $u\in H^2_{\mathrm{loc}}(\R^N)$ be real valued, with $uf(u)\in L^1_{\mathrm{loc}}(\R^N)$. Assume that $u$ satisfies the local energy identity \eqref{eq:energyTest}. Then almost every $z\in\R^N$ is an admissible centre for $u$.

 If $u\in C^2(\R^N)$, then every $z\in\R^N$ is an admissible centre. 
 
 Moreover, if $f$ also satisfies \eqref{eq:f2} and $z$ is an admissible centre, then $\int_{\R^N}|x-z|^{4-N}F(u)\,dx<\infty$.
\end{proposition}

Since the hypotheses are invariant under translations, an admissible centre can be moved to the origin.

\begin{proof}
By the Cauchy--Schwarz inequality, $|\Delta u|^2\le N|D^2u|^2$ almost everywhere. Hence it is enough to consider the other terms in \eqref{eq:completeWeighted}. Let $z\in\R^N$.

\textit{The integrals over $\{|x-z|\ge1\}$.} Let $R=2^j$, $j\ge0$. In $A_R(z)$ we have $|x-z|^{4-N}\le R^{4-N}$ and $|x-z|^{2-N}\le R^{2-N}$. By \cref{prop:local} on the ball $B_{2R}(z)$,
$$
\int_{A_R(z)}|x-z|^{4-N}\bigl(|D^2u|^2+uf(u)\bigr)dx\le CR^{4-N}R^{N-2a-4}=CR^{-2a},
$$
$$
\int_{A_R(z)}|x-z|^{2-N}|\nabla u|^2dx\le CR^{2-N}R^{N-2a-2}=CR^{-2a}.
$$
Since $a>0$, the series $\sum_{j\ge0}2^{-2aj}$ converges. Summing over the dyadic annuli $A_{2^j}(z)$, we obtain that the integrals over $\{|x-z|\ge1\}$ are finite, for every $z\in\R^N$.

\textit{The integrals over $\{|x-z|<1\}$.} If $u\in C^2(\R^N)$, then $u$, $\nabla u$ and $D^2u$ are bounded on $B_1(z)$, and so is $uf(u)$, while $|x-z|^{4-N}$ and $|x-z|^{2-N}$ are integrable there. In the general case we use Tonelli's theorem. Let $M>0$ and $C_N\decl\int_{B_1}|y|^{4-N}dy$. Then
$$
\begin{aligned}
 \int_{B_M}\int_{\{|x-z|<1\}}|x-z|^{4-N}
              &\bigl(|D^2u(x)|^2+u(x)f(u(x))\bigr)dx\,dz\\
 &\le C_N\int_{B_{M+1}}\bigl(|D^2u|^2+uf(u)\bigr)dx<\infty .
\end{aligned}
$$
Hence the inner integral is finite for almost every $z\in B_M$. The gradient term is treated in the same way, with the kernel $|x-z|^{2-N}$. Since $M$ is arbitrary, almost every $z\in\R^N$ is an admissible centre.

The last statement follows from $0\le F(u)\le C_Fuf(u)$; see \eqref{eq:Flower} and \eqref{eq:f2}.
\end{proof}

\section{The global weighted Rellich identity}\label{sec:completeRellich}
In this section we prove \cref{thm:complete}, following the steps described in the Introduction. Since the local estimates and the weighted integrability are proved in \cref{sec:energy}, the next step is a Rellich-type identity with a singular vector field.

In this section $w(x)\decl|x|^{4-N}$, and $N>4$ unless otherwise stated.

\subsection{The Rellich identity with a singular vector field}

\begin{lemma}[Local Rellich identity]\label{lem:stress}
Let $\Omega\subset\R^N$ be open, let $f\in C(\R)$ and $F(t)\decl\int_0^tf(s)\,ds$, and let $u\in C^4(\Omega)$ be a real-valued classical solution of $\Delta^2u+f(u)=0$ in $\Omega$. Then for every vector field $X\in C^2_c(\Omega;\R^N)$,
\begin{equation}\label{eq:stressIdentity}
\int_\Omega\left[
2\Delta u\sum_{i,j}(\partial_iX_j)\partial_{ij}u
+\Delta u\,\Delta X\cdot\nabla u
-(\operatorname{div}X)\left(\frac12|\Delta u|^2+F(u)\right)
\right]dx=0.
\end{equation}
\end{lemma}
\begin{proof}
We multiply the equation by $X\cdot\nabla u$, which is $C^2$ with compact support in $\Omega$, and we integrate. Two integrations by parts in the first term and a direct computation give
$$
\int_\Omega\Delta^2u\,(X\cdot\nabla u)=\int_\Omega\Delta u\,\Delta(X\cdot\nabla u)=
\int_\Omega\Big(\Delta u\,\Delta X\cdot\nabla u+2\Delta u\sum_{i,j}\partial_iX_j\,\partial_{ij}u+\Delta u\,X\cdot\nabla\Delta u\Big).
$$
For the last term, $\Delta u\,X\cdot\nabla\Delta u=\frac12X\cdot\nabla|\Delta u|^2$, and one integration by parts gives $\int\Delta u\,X\cdot\nabla\Delta u=-\frac12\int\operatorname{div}X\,|\Delta u|^2$. Finally $F'(u)\,X\cdot\nabla u=X\cdot\nabla F(u)$, so $\int F'(u)X\cdot\nabla u=-\int\operatorname{div}X\,F(u)$. Adding up, we obtain \eqref{eq:stressIdentity}.
\end{proof}
Identity \eqref{eq:stressIdentity} is a special case of the Rellich-type identity of~\cite[Corollary~2.1]{Mitidieri1993}, written for the operator $\Delta^2$ and a general vector field. The calculation above gives a direct proof in this setting.

\begin{definition}[Local Rellich identity]\label{def:rellich}
Let $f\in C(\R)$, and let $u\in H^2_{\mathrm{loc}}(\R^N)$ be real valued, with $F(u)\in L^1_{\mathrm{loc}}(\R^N)$. 
We say that $u$ satisfies the \emph{local Rellich identity} if \eqref{eq:stressIdentity} holds, with $\Omega=\R^N$, for every vector field $X\in C^\infty_c(\R^N;\R^N)$. 
\end{definition}
By \cref{lem:stress}, every classical solution $u\in C^4(\R^N)$ of \eqref{eq:problem} satisfies the local Rellich identity \eqref{eq:stressIdentity}. In \cref{sec:distributional} we prove that the same holds for the distributional solutions of \cref{thm:distributional}. Notice that, if $u$ satisfies the local Rellich identity \eqref{eq:stressIdentity}, then so does every translate $u(\cdot+z)$, $z\in\R^N$.

We take $X_0(x)\decl xw(x)=x|x|^{\beta}$ with $\beta\decl 4-N$, and let $\theta\decl x/|x|$. For $x\ne0$,
$$
\partial_iX_{0,j}=|x|^\beta\delta_{ij}+\beta|x|^{\beta-2}x_ix_j,\qquad
\Delta X_{0,j}=x_j\Delta|x|^\beta+2\partial_j|x|^\beta=\beta(\beta+N)|x|^{\beta-2}x_j,
$$
since $\Delta|x|^\beta=\beta(\beta+N-2)|x|^{\beta-2}$. As $\beta+N=4$, this gives
\begin{equation}\label{eq:weightedVector}
DX_0=w(I+\beta\theta\otimes\theta),\qquad
\operatorname{div}X_0=4w,\qquad
\Delta X_0=4\beta|x|^{2-N}x.
\end{equation}
Consequently, with $\partial_r\decl\theta\cdot\nabla$ and $\partial_{rr}u=\sum_{i,j}\theta_i\theta_j\partial_{ij}u$,
$$
\sum_{i,j}\partial_iX_{0,j}\,\partial_{ij}u=w\bigl(\Delta u+\beta\,\partial_{rr}u\bigr),\qquad
\Delta X_0\cdot\nabla u=4\beta\,w\,\frac{\partial_ru}{|x|}.
$$
Using these expressions, the integrand of \eqref{eq:stressIdentity} is pointwise equal to 
\begin{equation}\label{eq:pointwiseRellich}
\begin{aligned}
&2w\Delta u\bigl(\Delta u+\beta\,\partial_{rr}u\bigr)+4\beta w\Delta u\frac{\partial_ru}{|x|}-4w\Bigl(\frac12|\Delta u|^2+F(u)\Bigr)\\
&\qquad=2\beta\,w\,\Delta u\Bigl(\partial_{rr}u+\frac2{|x|}\partial_ru\Bigr)-4wF(u).
\end{aligned}
\end{equation}
The terms in $w|\Delta u|^2$ cancel exactly; this is the reason for the weight $|x|^{4-N}$.

The field $X_0$ is singular at the origin and extends over the whole space. In the next lemma, we localise it and then send the inner cutoff to the origin and the outer cutoff to infinity.

\begin{lemma}[Global weighted Rellich identity]\label{lem:weightedRellich}
Let $N>4$, let $f\in C(\R)$, and let $F(t)\decl\int_0^tf(s)\,ds$. Let $u\in H^2_{\mathrm{loc}}(\R^N)$ be real valued, with $F(u)\ge0$ almost everywhere and $F(u)\in L^1_{\mathrm{loc}}(\R^N)$. Assume that $u$ satisfies the local Rellich identity \eqref{eq:stressIdentity}, and that
\begin{equation}\label{eq:rellichIntegrable}
\int_{\R^N}\Bigl[|x|^{4-N}\bigl(|\Delta u|^2+|D^2u|^2+F(u)\bigr)+|x|^{2-N}|\nabla u|^2\Bigr]dx<\infty .
\end{equation}
Then 
\begin{equation}\label{eq:decisiveRellich}
2(N-4)\int_{\R^N}|x|^{4-N}\Delta u\Big(\partial_{rr}u+\frac2{|x|}\partial_ru\Big)dx+4\int_{\R^N}|x|^{4-N}F(u)\,dx=0
\end{equation}
with the two integrals absolutely convergent. 
\end{lemma}
Here $\partial_ru$ and $\partial_{rr}u$ are defined almost everywhere, since $u\in H^2_{\mathrm{loc}}(\R^N)$. By \cref{prop:weighted}, condition \eqref{eq:rellichIntegrable} holds if $f$ satisfies \eqref{eq:f1} and \eqref{eq:f2}, $u$ satisfies the local energy identity \eqref{eq:energyTest}, and the origin is an admissible centre for $u$.
\begin{proof}
The pointwise identity \eqref{eq:pointwiseRellich} is an algebraic identity among the derivatives of $u$ of order at most two, and it holds almost everywhere. Since $|\partial_{rr}u|\le|D^2u|$ and
$$|x|^{4-N}|\Delta u|\frac{|\partial_ru|}{|x|}\le\frac12|x|^{4-N}|\Delta u|^2+\frac12|x|^{2-N}|\nabla u|^2,$$
the right-hand side of \eqref{eq:pointwiseRellich} is integrable on $\R^N$, by \eqref{eq:rellichIntegrable}. In particular, both integrals in \eqref{eq:decisiveRellich} converge absolutely.

Let $0<\varepsilon<1/2$ and $R>1$, so that $2\varepsilon<1<R$. Let $\varphi_\varepsilon$ and $\varphi_R$ be the cutoff functions \eqref{eq:cutoffdef}, and set
$$\eta\decl(1-\varphi_\varepsilon)\,\varphi_R,\qquad X\decl\eta X_0 .$$
Then $0\le\eta\le1$, $\eta=0$ in $B_\varepsilon$ and outside $B_{2R}$, and $\eta=1$ for $2\varepsilon\le|x|\le R$. Hence $X\in C^\infty_c(\R^N\setminus\{0\};\R^N)$, and $\nabla\eta$ and $\Delta\eta$ vanish outside $A_\varepsilon\cup A_R$. Moreover $\eta=1-\varphi_\varepsilon$ in $A_\varepsilon$ and $\eta=\varphi_R$ in $A_R$. Since $u$ satisfies the local Rellich identity \eqref{eq:stressIdentity}, this identity holds for $X$, with $\Omega=\R^N$.

Since $X_j=\eta X_{0,j}$, we have
$$\partial_iX_j=\eta\,\partial_iX_{0,j}+\partial_i\eta\,X_{0,j},\qquad
\operatorname{div}X=\eta\operatorname{div}X_0+\nabla\eta\cdot X_0,$$
$$\Delta X_j=\eta\,\Delta X_{0,j}+2\nabla\eta\cdot\nabla X_{0,j}+\Delta\eta\,X_{0,j}.$$
We insert these formulas in the integrand of \eqref{eq:stressIdentity}. The terms in which $\eta$ is not differentiated give $\eta$ times the integrand computed with $X_0$, that is, by \eqref{eq:pointwiseRellich},
$$\eta\Big[2\beta\,w\,\Delta u\Big(\partial_{rr}u+\frac2{|x|}\partial_ru\Big)-4wF(u)\Big],\qquad \beta=4-N .$$
The remaining terms contain a derivative of $\eta$. Their sum is
$$E\decl2\Delta u\sum_{i,j}\partial_i\eta\,X_{0,j}\,\partial_{ij}u+\Delta u\sum_j\bigl(2\nabla\eta\cdot\nabla X_{0,j}+\Delta\eta\,X_{0,j}\bigr)\partial_ju-(\nabla\eta\cdot X_0)\Big(\frac12|\Delta u|^2+F(u)\Big),$$
and it vanishes outside $A_\varepsilon\cup A_R$. Therefore \eqref{eq:stressIdentity} reads
\begin{equation}\label{eq:splitRellich}
\int_{\R^N}\eta\Big[2\beta\,w\,\Delta u\Big(\partial_{rr}u+\frac2{|x|}\partial_ru\Big)-4wF(u)\Big]dx=-\int_{A_\varepsilon}E\,dx-\int_{A_R}E\,dx .
\end{equation}
Moreover, for a constant $C$ depending only on $N$,
\begin{equation}\label{eq:errorPointwise}
      \begin{aligned}
|E|\le C|\nabla\eta|\,|X_0|\bigl(|\Delta u|\,|D^2u|+|\Delta u|^2+F(u)\bigr)\\ +C\bigl(|\nabla\eta|\,|DX_0|+|\Delta\eta|\,|X_0|\bigr)|\Delta u|\,|\nabla u| .
\end{aligned}\end{equation}

Let $\rho\in\{\varepsilon,R\}$. In $A_\rho$ we have $|\nabla\eta|\le c_0/\rho$ and $|\Delta\eta|\le c_0/\rho^2$, by \eqref{eq:cutoff}. Since $\rho\le|x|\le2\rho$ there, \eqref{eq:weightedVector} gives $|X_0|=|x|w\le2\rho w$ and $|DX_0|\le Cw$. By \eqref{eq:errorPointwise} and Young's inequality, in $A_\rho$
$$\begin{aligned}
      |E|\le& Cw\Bigl(|\Delta u|^2+|D^2u|^2+F(u)+\frac{|\nabla u|^2}{\rho^2}\Bigr)\\
      \le& C\Bigl[|x|^{4-N}\bigl(|\Delta u|^2+|D^2u|^2+F(u)\bigr)+|x|^{2-N}|\nabla u|^2\Bigr],\end{aligned}
$$
where we used $\rho^{-2}\le4|x|^{-2}$ in $A_\rho$. Since $A_R\subset\{|x|>R\}$ and $A_\varepsilon\subset B_{2\varepsilon}$, we obtain
\begin{equation}\label{eq:rellichOuterError}
\int_{A_R}|E|\,dx\le C\int_{\{|x|>R\}}\Bigl[\,\cdots\Bigr]dx,\qquad
\int_{A_\varepsilon}|E|\,dx\le C\int_{B_{2\varepsilon}}\Bigl[\,\cdots\Bigr]dx,
\end{equation}
where $[\,\cdots]$ is the integrand of \eqref{eq:rellichIntegrable}. By \eqref{eq:rellichIntegrable}, the first integral tends to zero as $R\to+\infty$, and the second one as $\varepsilon\to0$. 

Finally, we let $\varepsilon\to0$ and $R\to+\infty$ in \eqref{eq:splitRellich}. The right-hand side tends to zero by \eqref{eq:rellichOuterError}. On the left side, $0\le\eta\le1$ and $\eta\to1$ in $\R^N\setminus\{0\}$, and the integrand without $\eta$ is integrable, as shown at the beginning of the proof. By dominated convergence we obtain
$$2\beta\int_{\R^N}w\,\Delta u\Big(\partial_{rr}u+\frac2{|x|}\partial_ru\Big)dx-4\int_{\R^N}wF(u)\,dx=0 .$$
Since $\beta=4-N$, this is \eqref{eq:decisiveRellich}.
\end{proof}

The first integral in \eqref{eq:decisiveRellich} is a quadratic form in $u$. We set
\begin{equation}\label{eq:definitionJ}
\mathcal J\decl\int_{\R^N}|x|^{4-N}\Delta u
\left(\partial_{rr}u+\frac2{|x|}\partial_ru\right)dx,
\end{equation}
so that \eqref{eq:decisiveRellich} reads $2(N-4)\mathcal J+4\int_{\R^N}|x|^{4-N}F(u)\,dx=0$. In the next subsection we prove that $\mathcal J\ge0$, which will allow us to conclude the proof of Theorem \ref{thm:complete}.

\subsection{Positivity of the quadratic form $\mathcal J$}
The next lemma does not use the equation. It holds for every real valued function in $H^2_{\mathrm{loc}}(\R^N\setminus\{0\})$ which satisfies suitable integrability conditions.
\begin{lemma}\label{lem:cylinder}
Let $N\ge1$ and let $u\in H^2_{\mathrm{loc}}(\R^N\setminus\{0\})$ be real valued and satisfy
$$\int_{\R^N}\bigl(|x|^{4-N}|D^2u|^2+|x|^{2-N}|\nabla u|^2\bigr)\,dx<\infty.$$  
Then the integral $\mathcal J$ defined in \eqref{eq:definitionJ} converges absolutely. Moreover, with $t\decl \log|x|$, $\theta\decl x/|x|$ and $V(t,\theta)\decl u(e^t\theta)$,
\begin{equation}\label{eq:Jpositive}
\mathcal J= \int_{\R\times\mathbb S^{N-1}} \left[|V_{tt}|^2+(N-2)|V_t|^2
+|\nabla_{\mathbb S^{N-1}}V_t|^2\right]dt\,d\theta .
\end{equation}
In particular, $\mathcal J\ge0$ for $N\ge2$.
\end{lemma}
\begin{proof}
\textit{Step 1: change of variables.} The map $(t,\theta)\mapsto e^t\theta$ is a $C^\infty$ diffeomorphism of $\R\times\mathbb S^{N-1}$ onto $\R^N\setminus\{0\}$. Hence $V\in H^2_{\mathrm{loc}}(\R\times\mathbb S^{N-1})$, and the formulas below, obtained by the chain rule, hold almost everywhere. With $r\decl |x|=e^t$ we have $r\partial_r=\partial_t$, hence
\begin{equation}\label{eq:cylinderDerivatives}
V_t=r\partial_ru,\qquad V_{tt}=r^2\partial_{rr}u+r\partial_ru,
\qquad \nabla_{\mathbb S^{N-1}}V=r\Pi_\theta\nabla u,
\end{equation}
where $\Pi_\theta\decl I-\theta\otimes\theta$. The Laplacian in polar coordinates, $\Delta u=\partial_{rr}u+\frac{N-1}r\partial_ru+\frac1{r^2}\Delta_{\mathbb S^{N-1}}u$, becomes
\begin{equation}\label{eq:cylinderLaplacian}
r^2\Delta u=V_{tt}+(N-2)V_t+\Delta_{\mathbb S^{N-1}}V,
\end{equation}
and $\partial_{rr}u+\frac2r\partial_ru=r^{-2}(V_{tt}+V_t)$. Since $dx=r^{N-1}dr\,d\theta=r^N\,dt\,d\theta$, the weight $|x|^{4-N}$ turns $dx$ into $r^4\,dt\,d\theta$, and
\begin{equation}\label{eq:cylinderJ}
\mathcal J=\int_{\R\times\mathbb S^{N-1}}
\left(V_{tt}+(N-2)V_t+\Delta_{\mathbb S^{N-1}}V\right)
\left(V_{tt}+V_t\right)\,dt\,d\theta.
\end{equation}

\noindent \textit{Step 2: integrability of each term.} Since $dt\,d\theta=r^{-N}dx$,
\begin{gather*}
\int|V_t|^2=\int|x|^{2-N}|\partial_ru|^2,\qquad
\int|\nabla_{\mathbb S^{N-1}}V|^2=\int|x|^{2-N}|\Pi_\theta\nabla u|^2,\\
\int|V_{tt}|^2\le2\int\bigl(|x|^{4-N}|D^2u|^2+|x|^{2-N}|\nabla u|^2\bigr).
\end{gather*}
Differentiating $\nabla_{\mathbb S^{N-1}}V=r\Pi_\theta\nabla u$ in $t$ gives $\nabla_{\mathbb S^{N-1}}V_t=r^2\Pi_\theta D^2u\,\theta+\nabla_{\mathbb S^{N-1}}V$, so $\int|\nabla_{\mathbb S^{N-1}}V_t|^2$ is bounded in the same way. By \eqref{eq:cylinderLaplacian}, $\Delta_{\mathbb S^{N-1}}V=r^2\Delta u-V_{tt}-(N-2)V_t$. 
Therefore, by the hypotheses, all these functions belong to $L^2(\R\times\mathbb S^{N-1})$. Hence every product below is integrable.

\noindent \textit{Step 3: an identity for smooth functions.} Let $W\in C^\infty(\R\times\mathbb S^{N-1})$. We expand the product
$$
\begin{aligned}
&\bigl(W_{tt}+(N-2)W_t+\Delta_{\mathbb S^{N-1}}W\bigr)\bigl(W_{tt}+W_t\bigr)\\
&\qquad=W_{tt}^2+(N-1)W_tW_{tt}+(N-2)W_t^2+\Delta_{\mathbb S^{N-1}}W\,W_{tt}+\Delta_{\mathbb S^{N-1}}W\,W_t .
\end{aligned}
$$
We integrate over $\mathbb S^{N-1}$, and we integrate by parts on $\mathbb S^{N-1}$ the two terms with $\Delta_{\mathbb S^{N-1}}W$. For every $t\in\R$ we obtain
\begin{eqnarray*}
\lefteqn{\int_{\mathbb S^{N-1}}\bigl(W_{tt}+(N-2)W_t+\Delta_{\mathbb S^{N-1}}W\bigr)\bigl(W_{tt}+W_t\bigr)\,d\theta}\\
&=&\int_{\mathbb S^{N-1}}\bigl[W_{tt}^2+(N-2)W_t^2\bigr]d\theta+\frac{N-1}2\,\partial_t\int_{\mathbb S^{N-1}}W_t^2\,d\theta\\
&&-\int_{\mathbb S^{N-1}}\nabla_{\mathbb S^{N-1}}W\cdot\nabla_{\mathbb S^{N-1}}W_{tt}\,d\theta-\int_{\mathbb S^{N-1}}\nabla_{\mathbb S^{N-1}}W\cdot\nabla_{\mathbb S^{N-1}}W_t\,d\theta\\
&=&\int_{\mathbb S^{N-1}}\bigl[W_{tt}^2+(N-2)W_t^2+|\nabla_{\mathbb S^{N-1}}W_t|^2\bigr]d\theta+\frac{N-1}2\,\partial_t\int_{\mathbb S^{N-1}}W_t^2\,d\theta\\
&&-\partial_t\int_{\mathbb S^{N-1}}\nabla_{\mathbb S^{N-1}}W\cdot\nabla_{\mathbb S^{N-1}}W_t\,d\theta-\frac12\,\partial_t\int_{\mathbb S^{N-1}}|\nabla_{\mathbb S^{N-1}}W|^2\,d\theta .
\end{eqnarray*}
In other words,
\begin{equation}\label{eq:cylinderPointwise}
J_W(t)=P_W(t)+M_W'(t)\qquad for\ every\ \ t\in\R,
\end{equation}
where
$$
J_W(t)\decl\int_{\mathbb S^{N-1}}\bigl(W_{tt}+(N-2)W_t+\Delta_{\mathbb S^{N-1}}W\bigr)\bigl(W_{tt}+W_t\bigr)(t,\theta)\,d\theta,
$$
$$
P_W(t)\decl\int_{\mathbb S^{N-1}}\left[|W_{tt}|^2+(N-2)|W_t|^2+|\nabla_{\mathbb S^{N-1}}W_t|^2\right](t,\theta)\,d\theta,
$$
$$
M_W(t)\decl \int_{\mathbb S^{N-1}}\left[
\frac{N-1}{2}|W_t|^2
-\nabla_{\mathbb S^{N-1}}W\cdot\nabla_{\mathbb S^{N-1}}W_t
-\frac12|\nabla_{\mathbb S^{N-1}}W|^2\right](t,\theta)\,d\theta.
$$

\noindent \textit{Step 4: approximation and conclusion.} We set $J\decl J_V$, $P\decl P_V$ and $M\decl M_V$. These functions are defined for almost every $t\in\R$. By Step~2 and Fubini's theorem, $J,P\in L^1(\R)$. By the Cauchy--Schwarz inequality, also $M\in L^1(\R)$. Moreover, by \eqref{eq:cylinderJ}, $\int_\R J\,dt=\mathcal J$, and $\int_\R P\,dt$ is the right-hand side of \eqref{eq:Jpositive}.

For $T>0$ we set $\chi_T(t)\decl\varphi_1(|t|/T)$, $t\in\R$, where $\varphi_1$ is the function in \eqref{eq:cutoffdef}. Clearly $\chi_T\in C^\infty_c(\R)$, $0\le\chi_T\le1$, $\chi_T=1$ on $[-T,T]$, $\chi_T=0$ outside $(-2T,2T)$, and $|\chi_T'|\le\|\varphi_1'\|_\infty/T$. By Step~1, $V\in H^2((-2T,2T)\times\mathbb S^{N-1})$. Hence there are $W_k\in C^\infty(\R\times\mathbb S^{N-1})$ with $W_k\to V$ in $H^2((-2T,2T)\times\mathbb S^{N-1})$. We multiply \eqref{eq:cylinderPointwise} with $W=W_k$ by $\chi_T$, and we integrate by parts in $t$. We obtain
$$
\int_\R J_{W_k}\chi_T\,dt=\int_\R P_{W_k}\chi_T\,dt-\int_\R M_{W_k}\chi_T'\,dt .
$$
The functions $J_{W_k}$, $P_{W_k}$ and $M_{W_k}$ are integrals over $\mathbb S^{N-1}$ of products of two derivatives of $W_k$ of order at most two. These derivatives converge in $L^2((-2T,2T)\times\mathbb S^{N-1})$, hence the products converge in $L^1((-2T,2T)\times\mathbb S^{N-1})$. As $k\to\infty$ we obtain
$$
\Bigl|\int_\R(J-P)\chi_T\,dt\Bigr|=\Bigl|\int_\R M\chi_T'\,dt\Bigr|\le\frac{\|\varphi_1'\|_\infty}{T}\,\|M\|_{L^1(\R)} .
$$
As $T\to\infty$, we have $\chi_T\to1$ pointwise and $|(J-P)\chi_T|\le|J|+|P|$. By dominated convergence $\int_\R J\,dt=\int_\R P\,dt$. This proves \eqref{eq:Jpositive}.
\end{proof}

\subsection{Proof of Theorem~\ref{thm:complete}}
The next proposition contains \cref{thm:complete} and, as we show in \cref{sec:distributional}, also \cref{thm:distributional}.

\begin{proposition}\label{prop:core}
Let $N\ge1$, and let $f\in C(\R)$ satisfy \eqref{eq:f1} and \eqref{eq:f2} for some $q>1$, $c_f>0$ and $C_F$. Let $u\in H^2_{\mathrm{loc}}(\R^N)$ be real valued, with $uf(u)\in L^1_{\mathrm{loc}}(\R^N)$. Assume that $u$ satisfies the local energy identity \eqref{eq:energyTest} and, if $N>4$, the local Rellich identity \eqref{eq:stressIdentity}. Then $u=0$ almost everywhere in $\R^N$.
\end{proposition}
\begin{proof}
We take $c_f=1$. By \eqref{eq:Flower} and \eqref{eq:f2}, $0\le F(u)\le C_Fuf(u)$, and hence $F(u)\in L^1_{\mathrm{loc}}(\R^N)$.

Let $1\le N\le4$. Then $N-2a-4<0$, and \eqref{eq:apriori} with $|u|^{q+1}\le uf(u)$ gives, for every $R>0$,
$$
\int_{B_R}|u|^{q+1}\le CR^{N-4-2a}\longrightarrow0\qquad(R\to\infty).
$$
Hence $u=0$ almost everywhere.

Let $N>4$. By \cref{prop:weighted} there is an admissible centre $z$ for $u$. The function $u(\cdot+z)$ satisfies the assumptions of the proposition, and the origin is an admissible centre for it. Hence we may assume that $z=0$. Then \eqref{eq:rellichIntegrable} holds by \cref{prop:weighted}, and \cref{lem:weightedRellich} gives \eqref{eq:decisiveRellich}, that is
$$2(N-4)\mathcal J+4\int_{\R^N}|x|^{4-N}F(u)\,dx=0 .$$
By \eqref{eq:rellichIntegrable}, the function $u$ satisfies the assumptions of \cref{lem:cylinder}, and hence $\mathcal J\ge0$. The second term is nonnegative by \eqref{eq:Flower}. Since $N>4$, both terms are nonnegative, and hence both vanish. Then, by \eqref{eq:Flower}, $\int_{\R^N}|x|^{4-N}|u|^{q+1}\,dx\le(q+1)\int_{\R^N}|x|^{4-N}F(u)\,dx=0$. As the weight is positive, $u=0$ almost everywhere.
\end{proof}

\begin{proof}[Proof of \cref{thm:complete}]
Let $u\in C^4(\R^N)$ be a classical solution of \eqref{eq:problem}. Then $u\in H^2_{\mathrm{loc}}(\R^N)$, the function $uf(u)$ is continuous, and $u$ satisfies the local energy identity \eqref{eq:energyTest} and, by \cref{lem:stress}, the local Rellich identity \eqref{eq:stressIdentity}. By \cref{prop:core}, $u=0$ almost everywhere. Since $u$ is continuous, $u\equiv0$.
\end{proof}

\begin{remark}[The second-order case]\label{rem:secondorder}
The analogous field gives a proof at second order which uses neither Kato's inequality nor the maximum principle. We briefly illustrate this proof. Let $N\ge1$, let $f\in C(\R)$ satisfy \eqref{eq:f1} and \eqref{eq:f2}, and let $u\in C^2(\R^N)$ solve $-\Delta u+f(u)=0$ in $\R^N$. Testing the equation with $X\cdot\nabla u$, where $X\in C^1_c(\R^N;\R^N)$, and integrating by parts, we obtain
$$
\int_{\R^N}\Bigl[\sum_{i,j}\partial_iX_j\,\partial_iu\,\partial_ju-\operatorname{div}X\Bigl(\frac12|\nabla u|^2+F(u)\Bigr)\Bigr]dx=0 .
$$
Let $X_1(x)\decl x|x|^{2-N}$ and $w_1(x)\decl|x|^{2-N}$. Then $DX_1=w_1\bigl(I+(2-N)\theta\otimes\theta\bigr)$, with $\theta=x/|x|$, and $\operatorname{div}X_1=2w_1$. Hence the terms in $w_1|\nabla u|^2$ cancel, and the integrand computed with $X_1$ is $-(N-2)w_1|\partial_ru|^2-2w_1F(u)$. Testing the equation with $u\varphi_R^k$ and arguing as in the proof of \cref{prop:local}, we obtain
$$
\int_{B_R}\bigl(|\nabla u|^2+uf(u)\bigr)\,dx\le CR^{N-2-\frac{4}{q-1}} .
$$
If $N\le2$, the exponent is negative and $u=0$. If $N>2$, the dyadic argument of \cref{prop:weighted} gives $\int_{\R^N}w_1\bigl(|\nabla u|^2+uf(u)\bigr)dx<\infty$, hence also $\int_{\R^N}w_1F(u)\,dx<\infty$ by \eqref{eq:f2}. We remove the cutoffs as in the proof of \cref{lem:weightedRellich}, and we obtain
$$
(N-2)\int_{\R^N}|x|^{2-N}|\partial_ru|^2\,dx+2\int_{\R^N}|x|^{2-N}F(u)\,dx=0 .
$$
Both terms are nonnegative, by \eqref{eq:Flower}. Hence $F(u)=0$, and $u\equiv0$ by \eqref{eq:Flower}. This gives a version of the theorem of Brezis~\cite{Brezis1984} for classical solutions, under \eqref{eq:f1} and \eqref{eq:f2}.

We point out that at second order the quadratic part of the identity is $|\partial_ru|^2$, and its sign is evident. At fourth order the field $X_0$ gives the form $\mathcal J$, whose sign requires \cref{lem:cylinder}. 

The same argument applies to gradient systems $-\Delta u+\nabla G(u)=0$, with $u:\R^N\to\R^m$, if $G(0)=0$, $\nabla G(z)\cdot z\ge c|z|^{q+1}$ and $G(z)\le C\,\nabla G(z)\cdot z$ for $z\in\R^m$.

Finally, let $N>4$. Since $\int_{\R\times\Sph}|V_t|^2\,dt\,d\theta=\int_{\R^N}|x|^{2-N}|\partial_ru|^2\,dx$, \eqref{eq:Jpositive} and \eqref{eq:decisiveRellich} give
$$
2(N-2)(N-4)\int_{\R^N}|x|^{2-N}|\partial_ru|^2\,dx+4\int_{\R^N}|x|^{4-N}F(u)\,dx\le0 .
$$
This has the same structure as the identity at second order.
\end{remark}

\section{Distributional solutions}
\label{sec:distributional}
In this section we prove \cref{thm:distributional}. By \cref{prop:core}, it is enough to prove that the distributional solutions belong to $H^2_{\mathrm{loc}}(\R^N)$ and that they satisfy the local energy identity \eqref{eq:energyTest} and the local Rellich identity \eqref{eq:stressIdentity}.

\begin{definition}[Distributional solutions]\label{def:distributional}
Let $\Omega\subset\R^N$ be open, and let $g:\Omega\times\R\to\R$ be a Carath\'eodory function. A function $u\in L^1_{\mathrm{loc}}(\Omega)$ is a distributional solution of
$$\Delta^2u+g(x,u)=0\quad in\ \ \Omega$$
if $g(\cdot,u)\in L^1_{\mathrm{loc}}(\Omega)$ and
\begin{equation}\label{eq:distributional}
\int_\Omega u\,\Delta^2\phi\,dx+\int_\Omega g(x,u)\,\phi\,dx=0\qquad for\ every\ \ \phi\in C^\infty_c(\Omega).
\end{equation}
In this case we also write $\Delta^2u+g(x,u)=0$ in $\mathcal D'(\Omega)$. For complex-valued $u$ and $g:\Omega\times\mathbb C\to\mathbb C$ the definition is the same, with complex-valued test functions $\phi$.
\end{definition}
Every classical solution $u\in C^4(\Omega)$ of $\Delta^2u+f(u)=0$, with $f\in C(\R)$, is a distributional solution.

Throughout this section $f\in C(\R)$ satisfies \eqref{eq:f1} for some $q>1$, $F(t)\decl\int_0^tf(s)\,ds$, $p\decl q+1>2$ and $p'\decl p/(p-1)$. We start from a distributional solution, in the sense of \cref{def:distributional},
\begin{equation}\label{dist:eq:definition}
 u\in L^1_{\mathrm{loc}}(\R^N),\qquad f(u)\in L^{p'}_{\mathrm{loc}}(\R^N),\qquad
 \Delta^2u+f(u)=0\qquad\text{in }\mathcal D'(\R^N).
\end{equation}
By \eqref{eq:f1}, $|f(t)|\ge c_f|t|^q$, so that $|u|^p\le c_f^{-p'}|f(u)|^{p'}$ and $u\in L^p_{\mathrm{loc}}(\R^N)$. Then H\"older's inequality gives $uf(u)\in L^1_{\mathrm{loc}}(\R^N)$. For the pure power $f(t)=|t|^{q-1}t$, \eqref{dist:eq:definition} means $u\in L^{q+1}_{\mathrm{loc}}(\R^N)$.

\begin{lemma}[Local energy regularity]\label{dist:lem:energy}
Let $f\in C(\R)$ satisfy \eqref{eq:f1} for some $q>1$, let $p\decl q+1$, and let $u$ be a real-valued function which satisfies \eqref{dist:eq:definition}. Then $u\in L^p_{\mathrm{loc}}(\R^N)\cap H^2_{\mathrm{loc}}(\R^N)$, and
\begin{equation}\label{dist:eq:weak}
 \int\Delta u\Delta\zeta+\int f(u)\zeta=0,
\end{equation}
for every compactly supported $\zeta\in H^2(\R^N)\cap L^{q+1}(\R^N)$. In particular, $u$ satisfies the local energy identity \eqref{eq:energyTest}.
\end{lemma}
The regularity $u\in H^2_{\mathrm{loc}}(\R^N)$ also follows from classical results: the interior $L^{p'}$ estimates for $\Delta^2$ (see, for instance,~\cite{GGS2010}) give $u\in W^{4,p'}_{\mathrm{loc}}(\R^N)$, and the Gagliardo--Nirenberg inequality \cite{Nirenberg1959} between $L^p$ and $W^{4,p'}$ gives $D^2u\in L^2_{\mathrm{loc}}$.
We give a direct proof, which uses only \cref{lem:gradient,lem:hessian}.
\begin{proof}
Let $u_\varepsilon\decl u*\rho_\varepsilon$ and
$h_\varepsilon\decl f(u)*\rho_\varepsilon$, where $\rho_\varepsilon$ is a smooth compactly supported approximate identity. Then
$\Delta^2u_\varepsilon=-h_\varepsilon$.
Fix $\chi\in C_c^\infty(\R^N)$, $0\le\chi\le1$. Testing this smooth equation
with $\chi^4u_\varepsilon$, and expanding the Laplacian of the product, gives
\begin{align*}
 \int\chi^4(\Delta u_\varepsilon)^2
 ={}&-\int\chi^4h_\varepsilon u_\varepsilon
-\int\Delta u_\varepsilon
 \left(2\nabla\chi^4\cdot\nabla u_\varepsilon+
                         u_\varepsilon\Delta\chi^4\right).
\end{align*}
By using Young's inequality and the interpolation estimate \eqref{eq:gradientWeighted} with $k=4$, $\phi=\chi$ and $\tau^2=\delta$, that is
$$
 \int\chi^2|\nabla u_\varepsilon|^2
 \le\delta\int\chi^4(\Delta u_\varepsilon)^2
      +C_{\chi,\delta}\int_{\operatorname{supp}\chi}u_\varepsilon^2,
$$
we obtain
\begin{equation}\label{dist:eq:uniform}
 \int\chi^4(\Delta u_\varepsilon)^2
 \le C_\chi\left(
 \|u_\varepsilon\|_{L^2(K)}^2+
 \|h_\varepsilon\|_{L^{p'}(K)}\|u_\varepsilon\|_{L^p(K)}\right),
\end{equation}
where $K$ is a fixed compact neighbourhood of the support of $\chi$.
The right-hand side is bounded uniformly as $\varepsilon\to0$: since
$p>2$, the local $L^2$ norm is controlled by the local $L^p$ norm, and
the nonlinear term is handled with the conjugate exponents $p,p'$.
Let $z\in\R^N$ and $R>0$, and choose $\chi=1$ on $B_{4R}(z)$. By \eqref{dist:eq:uniform}, $\int_{B_{4R}(z)}(\Delta u_\varepsilon)^2$ is bounded uniformly in $\varepsilon$. By \eqref{eq:unweightedGradient}, with $R$ replaced by $2R$, so is $\int_{B_{2R}(z)}|\nabla u_\varepsilon|^2$, and by \cref{lem:hessian} so is $\int_{B_R(z)}|D^2u_\varepsilon|^2$. Hence $(u_\varepsilon)$ is bounded in $H^2(B_R(z))$, and a subsequence converges weakly in $H^2(B_R(z))$. Since $u_\varepsilon\to u$ in $L^p(B_R(z))$, the limit is $u$. Hence $u\in H^2_{\mathrm{loc}}(\R^N)$.
Let $\phi\in C^\infty_c(\R^N)$. Since $u\in H^2_{\mathrm{loc}}(\R^N)$, two integrations by parts give $\int u\,\Delta^2\phi=\int\Delta u\,\Delta\phi$, and \eqref{eq:distributional} becomes
$$\int\Delta u\,\Delta\phi+\int f(u)\phi=0 .$$
Simultaneous approximation in $H^2$ and $L^p$ by smooth compactly
supported functions extends it to the claimed test class. Finally, for every $\phi\in C^\infty_c(\R^N)$ the function $\zeta=u\phi$ belongs to this class, and \eqref{dist:eq:weak} with $\zeta=u\phi$ is \eqref{eq:energyTest}.
\end{proof}

\begin{lemma}[Inner stationarity]\label{dist:lem:stationary}
Let $f\in C(\R)$ satisfy \eqref{eq:f1} and \eqref{eq:f3} for some $q>1$ and $\lambda\ge0$, and let $u$ be a real-valued function which satisfies \eqref{dist:eq:definition}. Then $u\in H^2_{\mathrm{loc}}(\R^N)$, $F(u)\in L^1_{\mathrm{loc}}(\R^N)$ and, for every vector field $X\in C^\infty_c(\R^N;\R^N)$,
\begin{equation}\label{dist:eq:stress}
\int_{\R^N}\left[
2\Delta u\sum_{i,j}(\partial_iX_j)\partial_{ij}u
+\Delta u\,\Delta X\cdot\nabla u
-(\operatorname{div}X)\left(\frac12|\Delta u|^2+F(u)\right)
\right]dx=0.
\end{equation}
\end{lemma}
Identity \eqref{dist:eq:stress} is \eqref{eq:stressIdentity} of \cref{lem:stress}, with $\Omega=\R^N$. Hence the lemma states that $u$ satisfies the local Rellich identity \eqref{eq:stressIdentity}, in the sense of \cref{def:rellich}. For a classical solution it follows from \cref{lem:stress}. Here we know only that the second derivatives of $u$ belong to $L^2_{\mathrm{loc}}$, and we cannot multiply the equation by $X\cdot\nabla u$: the products $\Delta^2u\,X\cdot\nabla u$ and $f(u)\,X\cdot\nabla u$ are not known to be integrable. We obtain \eqref{dist:eq:stress} from the minimality of $u$ with respect to local variations, by a change of the independent variable. If $f$ is nondecreasing, then $F$ is convex, and $u$ minimises the energy with respect to all perturbations with compact support. Under \eqref{eq:f3} this holds for perturbations supported in sufficiently small balls, and this is enough, since \eqref{dist:eq:stress} is linear in $X$.
\begin{proof}
By \cref{dist:lem:energy}, $u\in L^p_{\mathrm{loc}}(\R^N)\cap H^2_{\mathrm{loc}}(\R^N)$, and $uf(u)\in L^1_{\mathrm{loc}}(\R^N)$.

\textit{Step 0: consequences of \eqref{eq:f3}.} Let $H(t)\decl F(t)+\lambda t^2/2$. By \eqref{eq:f3}, $H'(t)=f(t)+\lambda t$ is nondecreasing, so that $H$ is convex and $H(t_2)\ge H(t_1)+H'(t_1)(t_2-t_1)$ for $t_1,t_2\in\R$. Since $H(t_2)-H(t_1)-H'(t_1)(t_2-t_1)=F(t_2)-F(t_1)-f(t_1)(t_2-t_1)+\frac\lambda2(t_2-t_1)^2$, we obtain
\begin{equation}\label{dist:eq:semiconvex}
F(t_2)-F(t_1)\ge f(t_1)(t_2-t_1)-\frac\lambda2(t_2-t_1)^2\qquad(t_1,t_2\in\R).
\end{equation}
With $t_1=t$ and $t_2=0$ this gives $F(t)\le tf(t)+\frac\lambda2t^2$. Since $F\ge0$ by \eqref{eq:Flower}, we have $0\le F(u)\le uf(u)+\frac\lambda2u^2$, and $F(u)\in L^1_{\mathrm{loc}}(\R^N)$.

Let $C_P$ be the constant of the Poincar\'e inequality $\int_{B_1}w^2\le C_P\int_{B_1}|\nabla w|^2$, $w\in H^1_0(B_1)$. By scaling, $\int_{B_r(x_0)}w^2\le C_Pr^2\int_{B_r(x_0)}|\nabla w|^2$ for $w\in H^1_0(B_r(x_0))$. Let $\zeta\in H^2(\R^N)$ have compact support in $B_r(x_0)$. We apply this inequality to $\zeta$ and to $\partial_i\zeta$, $1\le i\le N$, and we use the identity \eqref{eq:hessianLaplacian}. We obtain
\begin{equation}\label{dist:eq:poincare}
\int\zeta^2\le C_P^2r^4\int|\Delta\zeta|^2 .
\end{equation}
We fix $r>0$ such that $\lambda C_P^2r^4\le1$. In Steps~1--5 we assume that the support of $X$ is contained in an open ball $B$ of radius $r$, and in Step~6 we remove this restriction.

\textit{Step 1: minimality.} For $v\in H^2(B)\cap L^p(B)$ we set
$$\mathcal E(v)\decl\int_B\Big(\frac12|\Delta v|^2+F(v)\Big)dx\in[0,+\infty] .$$
By Step~0, $\mathcal E(u)<\infty$. Let $\zeta\in H^2(\R^N)\cap L^p(\R^N)$ have compact support in $B$. Then $\frac12|\Delta u+\Delta\zeta|^2-\frac12|\Delta u|^2=\Delta u\,\Delta\zeta+\frac12|\Delta\zeta|^2$, and \eqref{dist:eq:semiconvex} with $t_1=u$ and $t_2=u+\zeta$ gives
$$F(u+\zeta)-F(u)\ge f(u)\,\zeta-\frac\lambda2\zeta^2\qquad a.e.\ in\ \ B .$$
The function $f(u)\zeta$ is integrable, by H\"older's inequality. Integrating over $B$ and using \eqref{dist:eq:weak} and \eqref{dist:eq:poincare}, we obtain
\begin{equation}\label{dist:eq:minimal}
\mathcal E(u+\zeta)-\mathcal E(u)\ge\int_B\Delta u\,\Delta\zeta\,dx+\int_Bf(u)\,\zeta\,dx+\frac12\bigl(1-\lambda C_P^2r^4\bigr)\int_B|\Delta\zeta|^2dx\ge0 .
\end{equation}

\textit{Step 2: the inner variations.} Let $\Phi_s(x)\decl x+sX(x)$, and let $s_0>0$ be such that $s_0\|DX\|_\infty\le\frac12$. For $|s|\le s_0$ and $y\in\R^N$, the map $x\mapsto y-sX(x)$ is a contraction. Hence $\Phi_s$ is a bijection of $\R^N$, and, since $D\Phi_s=I+s\,DX$ is invertible, it is a $C^\infty$ diffeomorphism. Since $\Phi_s$ is the identity outside $B$, we have $\Phi_s(B)=B$. We denote by $\Psi_s\decl\Phi_s^{-1}$ its inverse; by the implicit function theorem, $(s,y)\mapsto\Psi_s(y)$ is $C^\infty$ in $[-s_0,s_0]\times\R^N$. Let
$$v_s\decl u\circ\Phi_s .$$
Then $v_s\in H^2(B)\cap L^p(B)$, and $v_s-u$ vanishes outside the support of $X$. Hence \eqref{dist:eq:minimal} with $\zeta=v_s-u$ gives
$$m(s)\decl\mathcal E(v_s)\ge\mathcal E(u)=m(0)\qquad(|s|\le s_0).$$

\textit{Step 3: change of variables.} For a smooth function $u$, the chain rule gives
\begin{equation}\label{dist:eq:chain}
\Delta v_s(x)=\sum_{k,l}A_s^{kl}(x)\,\partial_{kl}u\bigl(\Phi_s(x)\bigr)+\sum_kb_s^k(x)\,\partial_ku\bigl(\Phi_s(x)\bigr),
\end{equation}
where
$$A_s^{kl}\decl\sum_j\partial_j\Phi_s^k\,\partial_j\Phi_s^l,\qquad b_s^k\decl\Delta\Phi_s^k=s\,\Delta X_k .$$
For $u\in H^2(B)$, \eqref{dist:eq:chain} holds almost everywhere in $B$. Indeed, let $u_n\in C^\infty(\overline B)$ with $u_n\to u$ in $H^2(B)$. Since $\Phi_s$ and $\Psi_s$ have bounded derivatives and $\Phi_s(B)=B$, a change of variables shows that $u_n\circ\Phi_s\to u\circ\Phi_s$ in $H^2(B)$, and that the right-hand side of \eqref{dist:eq:chain} for $u_n$ converges in $L^2(B)$ to the right side for $u$.

In the integral $m(s)$, we make the change of variables $x=\Psi_s(y)$. Then $dx=\kappa_s(y)\,dy$, with $\kappa_s\decl|\det D\Psi_s|$, and $\Phi_s(B)=B$. We obtain
\begin{equation}\label{dist:eq:mchange}
m(s)=\int_B\Big[\frac12\Big(\sum_{k,l}\tilde A_s^{kl}\,\partial_{kl}u+\sum_k\tilde b_s^k\,\partial_ku\Big)^2+F(u)\Big]\kappa_s\,dy,
\end{equation}
where $\tilde A_s\decl A_s\circ\Psi_s$ and $\tilde b_s\decl b_s\circ\Psi_s$. In \eqref{dist:eq:mchange} the function $u$ and its derivatives are evaluated at $y$, and $s$ appears only in the coefficients $\tilde A_s$, $\tilde b_s$ and $\kappa_s$. 
These coefficients are $C^\infty$ in $(s,y)\in[-s_0,s_0]\times\overline B$.\footnote{This is why we change variables before differentiating: we never differentiate $u\circ\Phi_s$ with respect to $s$, which would require third derivatives of $u$ and the product $f(u)\,X\cdot\nabla u$.}

\textit{Step 4: differentiation.} For $|s|\le s_0$, the derivative with respect to $s$ of the integrand in \eqref{dist:eq:mchange} is bounded by $C\bigl(|D^2u|^2+|\nabla u|^2+F(u)\bigr)$, which is integrable on $B$ by Step~0. Hence $m$ is differentiable in $(-s_0,s_0)$, and $m'(0)$ is obtained by differentiating under the integral. Since $\Phi_s=I+sX$ and $\Psi_s(y)=y-sX(y)+O(s^2)$, uniformly in $y$, we have
$$\tilde A_s=I+s\bigl(DX+DX^T\bigr)+O(s^2),\qquad \tilde b_s=s\,\Delta X+O(s^2),\qquad \kappa_s=1-s\operatorname{div}X+O(s^2),$$
where $(DX)_{kl}=\partial_lX_k$. At $s=0$ the bracket in \eqref{dist:eq:mchange} is $\Delta u$, and, since $D^2u$ is symmetric,
$$\sum_{k,l}\bigl(\partial_lX_k+\partial_kX_l\bigr)\partial_{kl}u=2\sum_{i,j}\partial_iX_j\,\partial_{ij}u .$$
Therefore
$$m'(0)=\int_B\Big[\Delta u\Big(2\sum_{i,j}\partial_iX_j\,\partial_{ij}u+\Delta X\cdot\nabla u\Big)-\operatorname{div}X\Big(\frac12|\Delta u|^2+F(u)\Big)\Big]dy .$$

\textit{Step 5: conclusion.} The function $m$ has a minimum at the interior point $s=0$, hence $m'(0)=0$. Since $DX$, $\Delta X$ and $\operatorname{div}X$ vanish outside $B$, this is \eqref{dist:eq:stress}.

\textit{Step 6: general vector fields.} Let $X\in C^\infty_c(\R^N;\R^N)$. We cover the support of $X$ by finitely many open balls $B_1,\dots,B_K$ of radius $r$, and we choose $\chi_k\in C^\infty_c(B_k)$ with $\sum_k\chi_k=1$ on the support of $X$. Then $X=\sum_k\chi_kX$, and the support of $\chi_kX$ is contained in $B_k$. By Steps~1--5, \eqref{dist:eq:stress} holds for each $\chi_kX$. Since the left-hand side of \eqref{dist:eq:stress} is linear in $X$, it holds for $X$.
\end{proof}

\begin{proof}[Proof of \cref{thm:distributional}]
By \cref{dist:lem:energy}, $u\in H^2_{\mathrm{loc}}(\R^N)$, $uf(u)\in L^1_{\mathrm{loc}}(\R^N)$, and $u$ satisfies the local energy identity \eqref{eq:energyTest}. By \cref{dist:lem:stationary}, $u$ satisfies the local Rellich identity \eqref{eq:stressIdentity}. If $\lambda=0$, then \eqref{eq:f3} says that $f$ is nondecreasing, and \eqref{eq:f2} holds with $C_F=1$, as we observed in Section~\ref{sec:introduction}. If $\lambda>0$, then \eqref{eq:f2} is assumed. Hence $f$ satisfies \eqref{eq:f1} and \eqref{eq:f2}, and \cref{prop:core} gives $u=0$ almost everywhere.

If $f$ is nondecreasing, then {\eqref{eq:f3}} holds with $\lambda=0$.
In particular, this applies to the pure power $f(t)=|t|^{q-1}t$.
\end{proof}

\begin{remark}\label{dist:rem:minimal}
Assume only $f(u)\in L^1_{\mathrm{loc}}(\R^N)$, that is $u\in L^q_{\mathrm{loc}}(\R^N)$ for the pure power. Then H\"older's inequality no longer bounds the nonlinear term in \eqref{dist:eq:uniform}, and the product $h_\varepsilon u_\varepsilon$ has no sign, although $uf(u)\ge0$. Hence neither $u\in H^2_{\mathrm{loc}}$ nor $uf(u)\in L^1_{\mathrm{loc}}$ follows. If \eqref{eq:f2} holds but \eqref{eq:f3} fails, the function $m$ in the proof of \cref{dist:lem:stationary} is still differentiable, but we cannot prove that $m(s)\ge m(0)$, since \eqref{dist:eq:minimal} uses \eqref{eq:f3}. Hence we cannot show that $m'(0)=0$. Thus we do not know whether distributional solutions satisfy the local Rellich identity \eqref{eq:stressIdentity}. This is the case of the nonlinearity of \cref{rem:hypotheses}(d), which satisfies \eqref{eq:f1} and \eqref{eq:f2}.
\end{remark}

\begin{remark}\label{dist:rem:smallq}
If $q<3$, condition \eqref{eq:f2} is not needed in \cref{thm:distributional}. Indeed, in the proof it is used only to obtain $F(u)\in L^1_{\mathrm{loc}}(\R^N)$ and $\int_{\R^N}|x-z|^{4-N}F(u)\,dx<\infty$ at an admissible centre $z$. By Step~0 of the proof of \cref{dist:lem:stationary}, $0\le F(u)\le uf(u)+\frac\lambda2u^2$, which gives the first property. Moreover, by \eqref{eq:localbounds}, for $R\ge1$
$$
\int_{A_R(z)}|x-z|^{4-N}u^2\,dx\le CR^{4-N}R^{N-\frac{8}{q-1}}=CR^{4-\frac{8}{q-1}}.
$$
If $q<3$, then $8/(q-1)>4$, and the sum over $R=2^j$, $j\ge0$, converges. Near $z$ the integral is finite, since $u^2\le1+c_f^{-1}uf(u)$ and $z$ satisfies \eqref{eq:completeWeighted}.
\end{remark}

\begin{remark}[Relations among \eqref{eq:f1}, \eqref{eq:f2} and \eqref{eq:f3}]\label{rem:hypotheses}
The examples given after \eqref{eq:f1} in Section~\ref{sec:introduction} satisfy \eqref{eq:f2} and \eqref{eq:f3}. If $f$ is nondecreasing, then \eqref{eq:f3} holds with $\lambda=0$ and \eqref{eq:f2} holds with $C_F=1$. For $\lambda>0$, instead, \eqref{eq:f3} neither implies nor is implied by \eqref{eq:f2}, even under \eqref{eq:f1}. The two conditions play different roles: \eqref{eq:f2} is used only in \cref{prop:weighted,prop:core}, to obtain $F(u)\in L^1_{\mathrm{loc}}(\R^N)$ and $\int|x|^{4-N}F(u)<\infty$, while \eqref{eq:f3} is used only in \cref{dist:lem:stationary}.

In the following examples $q>1$, and every $f$ is odd.
\begin{enumerate}
\item[(a)] \emph{\eqref{eq:f1} holds, while \eqref{eq:f2} and \eqref{eq:f3} fail.} Condition \eqref{eq:f2} fails, for instance, for nonlinearities which stay above $|t|^q$ but oscillate strongly: $tf(t)$ can then come back to the size of $|t|^{q+1}$ at points where $F$ is much larger. Let $\Lambda(s)\decl \max\{0,1-4|s|\}$, a continuous hat function supported in $[-\frac14,\frac14]$ with $\int_\R\Lambda=\frac14$, and let $f$ be the odd function defined for $t\ge0$ by
$$
f(t)=t^q+\sum_{k\ge2}k^{q+2}\Lambda(t-k).
$$
The sum is locally finite, so $f\in C(\R)$, and $tf(t)\ge|t|^{q+1}$ because the added bumps have the sign of $t$. Thus \eqref{eq:f1} holds with $c_f=1$. At the points $t_k=k+\frac12$, which lie between two bumps, $t_kf(t_k)=t_k^{q+1}$, while $F(t_k)\ge\int_{k-1/4}^{k+1/4}k^{q+2}\Lambda(t-k)\,dt=k^{q+2}/4$. Hence $F(t_k)/(t_kf(t_k))\ge k^{q+2}/\bigl(4(k+\frac12)^{q+1}\bigr)\to\infty$, and \eqref{eq:f2} fails for every $C_F$. Moreover, on $(k,k+\frac14)$ the derivative of $f$ is $qt^{q-1}-4k^{q+2}$, which tends to $-\infty$; hence \eqref{eq:f3} fails.
\item[(b)] \emph{\eqref{eq:f1}, \eqref{eq:f2} and \eqref{eq:f3} hold, and $f$ is not monotone.} Let $f(t)=\sin(t)-t/100+t^3/30$, which satisfies \eqref{eq:f1} with $q=3$ and \eqref{eq:f2}, as observed in Section~\ref{sec:introduction}. Since $f'(t)=\cos t-\frac1{100}+\frac{t^2}{10}\ge-\frac{101}{100}$, condition \eqref{eq:f3} holds with $\lambda=\frac{101}{100}$, while $f'(\pi)=\frac{\pi^2}{10}-\frac{101}{100}<0$.
\item[(c)] \emph{\eqref{eq:f1} and \eqref{eq:f3} hold, \eqref{eq:f2} fails.} Let
$$
f(t)=|t|^{q-1}t+t\bigl(1+\sin\log|t|\bigr)\quad(t\ne0),\qquad f(0)=0 .
$$
Then $f\in C(\R)$ and $tf(t)\ge|t|^{q+1}$, so that \eqref{eq:f1} holds with $c_f=1$. For $t\ne0$ we have $f'(t)=q|t|^{q-1}+1+\sin\log|t|+\cos\log|t|\ge1-\sqrt2$; hence $f(t)+(\sqrt2-1)t$ is nondecreasing on each half-line, and, being continuous, on $\R$. Thus \eqref{eq:f3} holds with $\lambda=\sqrt2-1$. Let $t>0$ and $\sigma\decl\log t$. With the change of variables $s=te^{-y}$,
$$
\begin{aligned}
F(t)&\ge\int_0^ts\bigl(1+\sin\log s\bigr)\,ds=t^2\int_0^\infty e^{-2y}\bigl(1+\sin(\sigma-y)\bigr)\,dy\\
&=t^2\Bigl(\frac12+\frac{2\sin\sigma-\cos\sigma}5\Bigr).
\end{aligned}
$$
At the points $t_k\decl e^{-\pi/2-2k\pi}$, $k\ge1$, we have $\sin\sigma=-1$ and $\cos\sigma=0$, so that $F(t_k)\ge t_k^2/10$, while $t_kf(t_k)=t_k^{q+1}$. Hence $F(t_k)/(t_kf(t_k))\ge t_k^{1-q}/10\to\infty$, and \eqref{eq:f2} fails for every $C_F$.
\item[(d)] \emph{\eqref{eq:f1} and \eqref{eq:f2} hold, \eqref{eq:f3} fails.} Let
$$
f(t)=|t|^{q-1}t\Bigl(1+\frac12\sin(t^2)\Bigr).
$$
Then $tf(t)\ge\frac12|t|^{q+1}$, so that \eqref{eq:f1} holds with $c_f=\frac12$, and $F(t)\le\frac32\,\frac{|t|^{q+1}}{q+1}\le\frac3{q+1}\,tf(t)$, so that \eqref{eq:f2} holds with $C_F=\frac3{q+1}$. For $t>0$,
$$
f'(t)=t^{q-1}\Bigl(q\Bigl(1+\frac12\sin(t^2)\Bigr)+t^2\cos(t^2)\Bigr),
$$
and at the points $t_k\decl\sqrt{(2k+1)\pi}$ we get $f'(t_k)=t_k^{q-1}(q-t_k^2)\to-\infty$. Hence, for every $\lambda\ge0$, the function $f(t)+\lambda t$ is decreasing near $t_k$ when $k$ is large, and \eqref{eq:f3} fails.
\end{enumerate}
The nonlinearity (c) satisfies the assumptions of \cref{dist:lem:energy,dist:lem:stationary}, but not \eqref{eq:f2}, and it is covered neither by \cref{thm:complete} nor by \cref{thm:distributional}; see also the open problems in Section~\ref{sec:introduction}. The nonlinearity (d) satisfies the assumptions of \cref{thm:complete}, but not those of \cref{thm:distributional}.
\end{remark}

\section{Systems and complex-valued solutions}\label{sec:complex}
In this section we consider vector-valued functions $u=(u_1,\dots,u_M):\RN\to\R^M$, with $M\ge1$, and the system
\begin{equation}\label{eq:sysproblem}
\Delta^2u+g(u)=0\quad in\ \ \RN,
\end{equation}
where $g\in C(\R^M;\R^M)$. We assume that $g$ is the gradient of a real potential and that it satisfies the counterparts of \eqref{eq:f1}, \eqref{eq:f2} and \eqref{eq:f3}; the precise conditions are given in Section~\ref{sec:syssetting}. Complex-valued solutions are a special case. Indeed, a function $u:\RN\to\CO^m$ can be seen as a function with values in $\R^{2m}$, and for $m=1$ the model case $g(z)=\abs z^{q-1}z$ gives the equation $\Delta^2u+\abs u^{q-1}u=0$ for complex-valued $u$.

\subsection{Motivation}\label{sec:complexmotivation}
For the classical Schr\"odinger equation $i\psi_t+\Delta\psi=\nu\abs\psi^{q-1}\psi$ the dichotomy is well known. We call standing waves the solutions of the form $\psi(t,x)=e^{i\omega t}u(x)$, with $\omega\in\R$, and we call $u$ their profile. For this equation the profiles solve $-\Delta u+\omega u+\nu\abs u^{q-1}u=0$. For $\omega>0$, $N\ge3$ and $1<q<(N+2)/(N-2)$, ground states exist in the focusing case $\nu=-1$~\cite{BerestyckiLions1983}. In the defocusing case $\nu=1$, testing with $\bar u$ excludes nontrivial solutions in $H^1(\RN)\cap L^{q+1}(\RN)$, and the Morawetz estimates exclude more generally solutions of soliton type~\cite{Cazenave2003}. In the terminology of~\cite{Tao2006}, defocusing equations are those in which soliton-type behaviour is prohibited. These arguments require some integrability at infinity. Without conditions at infinity one uses Kato's inequality~\cite{Kato1972}: if $u\in L^1_{\mathrm{loc}}(\RN)$ is complex valued and $\Delta u\in L^1_{\mathrm{loc}}(\RN)$, then
$$\Delta\abs u\ge\Re\Big(\frac{\bar u}{\abs u}\,\Delta u\Big)\qquad in\ \ \mathcal D'(\RN),$$
where $\bar u/\abs u\decl0$ on $\{u=0\}$. In~\cite[Theorems~6.1 and~6.3]{DM2018} we extended this inequality to sub-Laplacians on Carnot groups, and we deduced a reduction principle: if $\Delta u=f(x,\abs u)\,u/\abs u$, then $\Delta\abs u\ge f(x,\abs u)$, and Liouville theorems for complex-valued solutions follow from those for nonnegative ones. See also~\cite{DM2012}.

Complex-valued solutions of coercive biharmonic equations arise as standing waves of fourth-order Schr\"odinger equations. Fourth-order nonlinear Schr\"odinger equations were studied by Karpman \cite{Karpman1996} and by Karpman and Shagalov \cite{KarpmanShagalov2000}, in order to describe the role of higher-order dispersion in the self-focusing of wave beams. As observed in \cite{FIP2002}, these equations model the propagation of intense laser beams in a bulk medium with Kerr nonlinearity; see also~\cite{BKS2000,Pausader2007,Pausader2009}. In its simplest form the equation reads
$$i\psi_t+\Delta^2\psi+\nu\abs\psi^{q-1}\psi=0\quad in\ \ \R\times\RN,\qquad \nu\in\{-1,1\},$$
where $\psi$ is complex valued and $q>1$; in the physical models a second-order term $\mu\Delta\psi$ is also present. For smooth solutions which decay at infinity, the mass $\int_{\RN}\abs\psi^2dx$ and the energy
$$E(\psi)\decl\frac12\int_{\RN}\abs{\Delta\psi}^2dx+\frac{\nu}{q+1}\int_{\RN}\abs\psi^{q+1}dx$$
are conserved. As for the classical Schr\"odinger equation, the case $\nu=1$, in which $E$ is positive, is called defocusing, and the case $\nu=-1$ focusing; see for instance~\cite{FJMM2022}. We write the standing waves of this equation as $\psi(t,x)=e^{-i\omega t}u(x)$, with $\omega\in\R$. A function of this form is a solution if and only if
\begin{equation}\label{eq:cxprofile}
\Delta^2u+\omega u+\nu\abs u^{q-1}u=0\quad in\ \ \RN .
\end{equation}
In the defocusing case with $\omega\ge0$, \eqref{eq:cxprofile} is \eqref{eq:sysproblem}, with $M=2$ and $\CO=\R^2$, for $g(z)=\omega z+\abs z^{q-1}z$, which clearly satisfies all our assumptions; see the examples in Section~\ref{sec:syssetting}.

Standing waves exist in the focusing case. Ground states, that is, optimisers of suitable Gagliardo--Nirenberg inequalities, solve \eqref{eq:cxprofile} with $\nu=-1$ and $\omega>0$; they give solutions which do not scatter, and they appear as thresholds in the study of scattering and blow-up. See~\cite{FIP2002,PausaderShao2010,BoulengerLenzmann2017,FJMM2022}. These profiles are a priori complex-valued: the variational problems are set in spaces of complex-valued functions, and the fact that ground states can be chosen to be real-valued and radial is a theorem, proved by rearrangement in Fourier space. See~\cite[Proposition~A.2]{BoulengerLenzmann2017}, where this is proved when $(q-1)/2$ is an integer. At fourth order, the reduction to real-valued ground states therefore requires a separate argument.

For the defocusing sign, the nonexistence of standing waves of finite energy is elementary. Indeed, if $\omega\ge0$ and $u\in H^2(\RN;\CO)\cap L^{q+1}(\RN;\CO)$ solves \eqref{eq:cxprofile} with $\nu=1$, testing with $\bar u$ gives
$$\int_{\RN}\Big(\abs{\Delta u}^2+\omega\abs u^2+\abs u^{q+1}\Big)dx=0,$$
and $u\equiv0$. The dynamical theory gives much more. Global well-posedness and, in several ranges of exponents and dimensions, scattering for the defocusing equation were proved by Pausader~\cite{Pausader2007,Pausader2009}, by Pausader and Shao in the mass-critical case~\cite{PausaderShao2010}, and by Miao, Xu and Zhao in the energy-critical case for $N\ge9$ \cite{MXZ2011}. 
Roughly speaking, in these cases every solution of finite mass or energy behaves for large times as a solution of the linear equation.\footnote{A nontrivial standing wave does not have this behaviour. Indeed, its modulus does not depend on $t$, so that it does not satisfy global space-time bounds and does not scatter.} These results hold for particular values of $q$ and $N$ and, in some cases, only for radial data. Alejo and Corcho~\cite[Theorem~4.4(1)]{AlejoCorcho2025} proved, by a virial identity, that for energy-subcritical exponents the defocusing equation, including a second-order term with the appropriate sign, has no nontrivial time-periodic solutions that are smooth, belong to $H^2(\RN)$ and decay exponentially at infinity.
In particular, it has no standing waves in that class. To the best of our knowledge, all the available nonexistence results for standing waves of the defocusing equation require some decay or integrability of the profile at infinity. Remark~\ref{rem:cxstanding} below shows that no such condition is needed: for every $q>1$, every $N\ge1$ and every $\omega\ge0$, the only standing wave $e^{-i\omega t}u(x)$ with $u\in C^4(\RN;\CO)$ is zero, and the same holds for distributional standing waves with $u\in L^{q+1}_{\mathrm{loc}}(\RN;\CO)$. The restriction $\omega\ge0$ cannot be removed without conditions at infinity: if $\omega<0$, every constant $c\in\CO$ with $\abs c^{q-1}=-\omega$ solves \eqref{eq:cxprofile} with $\nu=1$.

The passage from real-valued to complex-valued solutions is not a formality. If $u=u_1+iu_2$ solves $\Delta^2u+\abs u^{q-1}u=0$, the components solve the system
$$\Delta^2u_j+\abs u^{q-1}u_j=0,\qquad j=1,2,$$
coupled through $\abs u=(u_1^2+u_2^2)^{1/2}$. Each $u_j$ solves a linear equation with the nonnegative potential $\abs u^{q-1}$, which in general differs from $\abs{u_j}^{q-1}$, and not the scalar equation \eqref{eq:problem}. Only when $u$ has a constant phase, $u=e^{i\theta_0}v$ with $\theta_0\in\R$ and $v$ real valued, does the problem reduce to the real case. Hence Theorems~\ref{thm:complete} and~\ref{thm:distributional} give, by themselves, no information on complex-valued solutions. The same holds for general systems, whose components are coupled through the nonlinearity.

As we said in the Introduction, there is no Kato inequality for $\Delta^2$, and this reduction is not available. The proofs of Sections~\ref{sec:energy}--\ref{sec:distributional}, however, use only integral identities, obtained by testing the equation with $u$ or with $X\cdot\nabla u$, multiplied by cutoff functions. These identities hold also for systems, by summing over the components. We show that all the results of this paper hold for gradient systems, and in particular for complex-valued solutions.

\subsection{Setting and results}\label{sec:syssetting}
We write $a\cdot b$ for the scalar product in $\R^M$, and for $u=(u_1,\dots,u_M)$ we set
$$|\nabla u|^2\decl\sum_{j=1}^M|\nabla u_j|^2,\qquad |D^2u|^2\decl\sum_{j=1}^M|D^2u_j|^2.$$
We consider the following conditions, for some $q>1$, $c_g>0$ and $C_G\ge0$: there is $G\in C^1(\R^M;\R)$ with $G(0)=0$ and
\begin{equation}\label{eq:g0}
g=\nabla G;\tag{$g_0$}
\end{equation}
\begin{equation}\label{eq:g1}
g(z)\cdot z\ge c_g|z|^{q+1}\qquad(z\in\R^M);\tag{$g_1$}
\end{equation}
\begin{equation}\label{eq:g2}
G(z)\le C_G\,g(z)\cdot z\qquad(z\in\R^M).\tag{$g_2$}
\end{equation}
For distributional solutions we also use the counterpart of \eqref{eq:f3}:
\begin{equation}\label{eq:g3}
\text{there is }\lambda\ge0\text{ such that }z\mapsto G(z)+\frac\lambda2|z|^2\text{ is convex on }\R^M.\tag{$g_3$}
\end{equation}
Condition \eqref{eq:g0} says that $g$ is the gradient of $G$, that is, the system has a variational structure. For $M=1$ it is automatic, with $G=F$, and \eqref{eq:g1}, \eqref{eq:g2} and \eqref{eq:g3} are \eqref{eq:f1}, \eqref{eq:f2} and \eqref{eq:f3}. Indeed, for $M=1$ condition \eqref{eq:f3} means that $F(t)+\frac\lambda2t^2$ is convex.

\emph{Complex-valued functions.} Let $u=(u_1,\dots,u_m):\RN\to\CO^m$ and $g\in C(\CO^m;\CO^m)$. We identify $z=(z_1,\dots,z_m)\in\CO^m$ with $(\Re z_1,\Im z_1,\dots,\Re z_m,\Im z_m)\in\R^{2m}$. Then the scalar product of $\R^{2m}$ reads
$$
a\cdot b=\sum_{j=1}^m\bigl(\Re a_j\,\Re b_j+\Im a_j\,\Im b_j\bigr)=\Re\sum_{j=1}^ma_j\bar b_j\qquad(a,b\in\CO^m),
$$
and $|z|^2=\sum_j|z_j|^2$. With this identification, the system $\Delta^2u+g(u)=0$ is \eqref{eq:sysproblem} with $M=2m$, written for the real and the imaginary parts of the components. Condition \eqref{eq:g0} means $g_j=\partial_{\Re z_j}G+i\,\partial_{\Im z_j}G$ for $j=1,\dots,m$, and \eqref{eq:g1} and \eqref{eq:g2} read
$$
\Re\sum_{j=1}^mg_j(z)\,\bar z_j\ge c_g|z|^{q+1},\qquad G(z)\le C_G\,\Re\sum_{j=1}^mg_j(z)\,\bar z_j\qquad(z\in\CO^m).
$$
For a single complex-valued function, that is for $m=1$, the scalar product is $\Re(a\bar b)$.

We give some examples.
\begin{itemize}
\item[-] Let $f\in C(\R)$ satisfy \eqref{eq:f1} and \eqref{eq:f2}. By \eqref{eq:f1}, $f(0)=0$. The function $g(z)=f(\abs z)\,z/\abs z$, with $g(0)=0$, satisfies \eqref{eq:g0}--\eqref{eq:g2} with $G(z)\decl F(\abs z)$, $c_g=c_f$ and $C_G=C_F$; indeed $F(\abs z)=o(\abs z)$ as $z\to0$, so that $G\in C^1(\R^M)$ and $\nabla G(0)=0$. If $f$ is odd, then $g(te)=f(t)e$ for every $t\in\R$ and every unit vector $e\in\R^M$. In particular $g(z)=\abs z^{q-1}z$, with $G(z)\decl \abs z^{q+1}/(q+1)$. If $f$ satisfies \eqref{eq:f3}, then $g$ satisfies \eqref{eq:g3} with the same $\lambda$: the function $H(t)\decl F(t)+\frac\lambda2t^2$ is convex, and it is nondecreasing on $[0,\infty)$, since $H'(t)=f(t)+\lambda t\ge0$ for $t\ge0$; hence $H(\abs z)=G(z)+\frac\lambda2\abs z^2$ is convex.
\item[-] Let $f$ be as above. Then $g(z)=\bigl(f(z_1),\dots,f(z_M)\bigr)$ satisfies \eqref{eq:g0}--\eqref{eq:g2} with $G(z)\decl \sum_jF(z_j)$, $c_g=M^{(1-q)/2}c_f$ and $C_G=C_F$. If $f$ satisfies \eqref{eq:f3}, then $g$ satisfies \eqref{eq:g3}, since $G(z)+\frac\lambda2\abs z^2=\sum_jH(z_j)$. For $M=2$ and $\CO=\R^2$ this is $g(z)=f(\Re z)+if(\Im z)$.
\item[-] For $\omega\ge0$, the function $g(z)=\omega z+\abs z^{q-1}z$ satisfies \eqref{eq:g0}--\eqref{eq:g3} with $G(z)\decl \frac\omega2\abs z^2+\frac{1}{q+1}\abs z^{q+1}$, $c_g=1$, $C_G=\frac12$ and $\lambda=0$. For $\omega=0$ we obtain the pure power $g(z)=\abs z^{q-1}z$.
\end{itemize}
Further examples, given by coupled Schr\"odinger systems, are discussed in \cref{rem:syscoupled}.

\begin{theorem}[Classical solutions of systems]\label{teo:systems}
Let $N\ge1$ and $M\ge1$, and let $g\in C(\R^M;\R^M)$ satisfy \eqref{eq:g0}, \eqref{eq:g1} and \eqref{eq:g2} for some $q>1$, $c_g>0$ and $C_G$. Every classical solution $u\in C^4(\RN;\R^M)$ of \eqref{eq:sysproblem} is identically zero.
\end{theorem}
\begin{theorem}[Distributional solutions of systems]\label{teo:sysdistributional}
Let $N\ge1$ and $M\ge1$, and let $g\in C(\R^M;\R^M)$ satisfy \eqref{eq:g0}, \eqref{eq:g1} and \eqref{eq:g3} for some $q>1$, $c_g>0$ and $\lambda\ge0$. If $\lambda>0$, assume also that $g$ satisfies \eqref{eq:g2} for some $C_G$. Let $u\in L^1_{\mathrm{loc}}(\RN;\R^M)$, with $g(u)\in L^{(q+1)/q}_{\mathrm{loc}}(\RN;\R^M)$. If
$$\Delta^2u+g(u)=0\qquad\text{in }\mathcal D'(\RN),$$
then $u=0$ almost everywhere.

In particular, this holds for every distributional solution $u\in L^{q+1}_{\mathrm{loc}}(\RN;\R^M)$ of $\Delta^2u+\abs u^{q-1}u=0$.
\end{theorem}
For $M=1$, \cref{teo:systems,teo:sysdistributional} are \cref{thm:complete,thm:distributional}. By the identification above, they apply to systems of complex-valued functions, with $M=2m$, and in particular, for $m=1$, to complex-valued solutions of $\Delta^2u+g(u)=0$. As in the real case, no symmetry or condition at infinity is assumed.

\begin{remark}[Standing waves]\label{rem:cxstanding}
Let $\omega\ge0$ and $q>1$. If $v(t,x)=e^{-i\omega t}u(x)$, with $u\in C^4(\RN;\CO)$, solves
$$iv_t+\Delta^2v+\abs v^{q-1}v=0\quad in\ \ \R\times\RN,$$
then $u$ solves $\Delta^2u+g(u)=0$ with $g(z)=\omega z+\abs z^{q-1}z$, and $u\equiv0$ by \cref{teo:systems}, with $M=2$. The same conclusion holds if $u\in L^{q+1}_{\mathrm{loc}}(\RN;\CO)$ and $v$ solves the equation in $\mathcal D'(\R\times\RN)$. Indeed, by testing with $\eta(t)\varphi(x)$, where $\eta\in C^\infty_c(\R)$ and $\int_\R e^{-i\omega t}\eta(t)\,dt\ne0$, we see that $u$ solves $\Delta^2u+g(u)=0$ in $\mathcal D'(\RN)$. Moreover $g(u)\in L^{(q+1)/q}_{\mathrm{loc}}(\RN)$, and $u=0$ almost everywhere by \cref{teo:sysdistributional}. Thus this fourth-order Schr\"odinger equation has no nontrivial standing waves of this form, classical or distributional, for every $q>1$ and every $N$, with no condition at infinity. A related observation, deduced from Liouville theorems for real-valued solutions, follows Theorem~1.6 in~\cite{DM2022}. Here the profile $u$ may be complex valued.
\end{remark}

\begin{remark}[Coupled Schr\"odinger systems]\label{rem:syscoupled}
Let $m\ge1$ and $q>1$, let $\beta=(\beta_{jk})$ be a real symmetric $m\times m$ matrix with $\beta_{jk}\ge0$ and $\beta_{jj}>0$, and let $\omega_1,\dots,\omega_m\ge0$. Consider the system
$$
i\partial_t\psi_j+\Delta^2\psi_j+\Big(\sum_{k=1}^m\beta_{jk}|\psi_k|^{\frac{q+1}2}\Big)|\psi_j|^{\frac{q-3}2}\psi_j=0\quad in\ \ \R\times\RN,\qquad j=1,\dots,m,
$$
where $|\psi_j|^{\frac{q-3}2}\psi_j\decl0$ if $\psi_j=0$. For $q=3$ this is the cubic system with coupling $\big(\sum_k\beta_{jk}|\psi_k|^2\big)\psi_j$. If $\psi_j(t,x)=e^{-i\omega_jt}u_j(x)$, with $u=(u_1,\dots,u_m)\in C^4(\RN;\CO^m)$, then $u$ solves $\Delta^2u+g(u)=0$ with
$$
g_j(u)=\omega_ju_j+\Big(\sum_{k=1}^m\beta_{jk}|u_k|^{\frac{q+1}2}\Big)|u_j|^{\frac{q-3}2}u_j,\qquad
G(u)=\frac12\sum_{j=1}^m\omega_j|u_j|^2+\frac1{q+1}\sum_{j,k=1}^m\beta_{jk}|u_j|^{\frac{q+1}2}|u_k|^{\frac{q+1}2} .
$$
Since $\beta$ is symmetric, \eqref{eq:g0} holds, and $G\in C^1(\CO^m)$ because $q>1$. Moreover
$$
\Re\sum_{j=1}^mg_j(u)\,\bar u_j=\sum_{j=1}^m\omega_j|u_j|^2+\sum_{j,k=1}^m\beta_{jk}|u_j|^{\frac{q+1}2}|u_k|^{\frac{q+1}2}\ge\min_j\beta_{jj}\sum_{j=1}^m|u_j|^{q+1}\ge\min_j\beta_{jj}\,m^{\frac{1-q}2}|u|^{q+1},
$$
so that \eqref{eq:g1} holds. Since the last sum is nonnegative and $\frac1{q+1}<\frac12$, we have $G(u)\le\frac12\Re\sum_jg_j(u)\bar u_j$, that is \eqref{eq:g2} with $C_G=\frac12$. By \cref{teo:systems}, $u\equiv0$. If, in addition, $\beta$ is positive semidefinite, then $s\mapsto\sum_{j,k}\beta_{jk}s_js_k$ is convex and nondecreasing in each variable on $[0,\infty)^m$. Since each function $u_j\mapsto|u_j|^{\frac{q+1}2}$ is convex, $G$ is convex, and \eqref{eq:g3} holds with $\lambda=0$. In this case, arguing as in \cref{rem:cxstanding}, the conclusion holds also for distributional standing waves with $u\in L^{q+1}_{\mathrm{loc}}(\RN;\CO^m)$. 

Another example is the nonlinearity $|\psi|^{q-1}\psi_j$, with $|\psi|^2=\sum_k|\psi_k|^2$. In this case $G(u)=\frac12\sum_j\omega_j|u_j|^2+\frac1{q+1}|u|^{q+1}$ is convex, and all the conditions hold.
\end{remark}

\subsection{Proofs}\label{sec:sysproofs}
\begin{lemma}\label{lem:sysalgebra}
\begin{enumerate}
\item[(i)] Assume \eqref{eq:g0}. If $\Omega\subset\RN$ is open, $u\in C^1(\Omega;\R^M)$ and $X:\Omega\to\RN$, then $\sum_{j=1}^Mg_j(u)\,X\cdot\nabla u_j=X\cdot\nabla\big(G(u)\big)$.
\item[(ii)] Assume \eqref{eq:g0} and \eqref{eq:g1}. Then $G(z)\ge\frac{c_g}{q+1}\abs z^{q+1}$ for every $z\in\R^M$.
\end{enumerate}
\end{lemma}
\begin{proof}
Claim (i) follows from \eqref{eq:g0} and the chain rule. For $z\in\R^M$ and $0<\tau\le1$, \eqref{eq:g0} and \eqref{eq:g1} give
$$\frac{d}{d\tau}G(\tau z)=g(\tau z)\cdot z=\frac1\tau\,g(\tau z)\cdot(\tau z)\ge c_g\tau^q\abs z^{q+1}.$$
Integrating on $(0,1)$ and using $G(0)=0$ we obtain (ii).
\end{proof}
Arguing as in \cref{rem:normalisation}, we may assume $c_g=1$: if $\vartheta\decl c_g^{1/(q-1)}$, then $g_\vartheta(z)\decl \vartheta g(z/\vartheta)$ satisfies \eqref{eq:g0} with $G_\vartheta(z)\decl \vartheta^2G(z/\vartheta)$, \eqref{eq:g1} with $c_g=1$, and \eqref{eq:g2} and \eqref{eq:g3} with the same $C_G$ and $\lambda$.

The identities of Sections~\ref{sec:energy}--\ref{sec:distributional} are obtained by multiplying the equation by $\mathcal Lu$, where $\mathcal L$ is a linear operator with real coefficients ($\mathcal Lu=u\varphi_R^k$ or $\mathcal Lu=X\cdot\nabla u$), and by integrating by parts. For a system we multiply the $j$-th equation by $\mathcal Lu_j$, and we sum over $j$. The integrations by parts performed on each term in the real case use no equation. The nonlinearity contributes $g(u)\cdot u\,\varphi_R^k$ when $\mathcal Lu=u\varphi_R^k$, and $X\cdot\nabla G(u)$ when $\mathcal Lu=X\cdot\nabla u$, by \cref{lem:sysalgebra}(i). Finally, every inequality used in those sections involves only absolute values, and by the Cauchy--Schwarz inequality in $\R^M$ it remains true for vector-valued functions, with the notation above; for instance, $\bigl|\sum_j\Delta u_j\nabla u_j\bigr|\le\abs{\Delta u}\,\abs{\nabla u}$. We only indicate the points where some care is needed.

\begin{proof}[Proof of \cref{teo:systems}]
We take $c_g=1$.

\noindent\emph{Local estimates.} We test the $j$-th equation of \eqref{eq:sysproblem} with $u_j\varphi_R^k$, where $\varphi_R$ is the cutoff function \eqref{eq:cutoffdef}, and we sum over $j$; the same computation holds with the translates $\varphi_R(\cdot-z)$. We obtain
$$\int\abs{\Delta u}^2\varphi_R^k+\int g(u)\cdot u\,\varphi_R^k=-2\sum_{j=1}^M\int\Delta u_j\,\nabla u_j\cdot\nabla\varphi_R^k-\sum_{j=1}^M\int\Delta u_j\,u_j\,\Delta\varphi_R^k,$$
which is the counterpart of \eqref{eq:energyIdentity}, and $\int g(u)\cdot u\,\varphi_R^k\ge\int\abs u^{q+1}\varphi_R^k$ by \eqref{eq:g1}. \Cref{lem:gradient,lem:hessian} apply to each $u_j$; adding, \eqref{eq:gradientWeighted}, \eqref{eq:unweightedGradient} and \eqref{eq:ballHessian} hold for $u$. The rest of the proof of \cref{prop:local} uses only Young's and H\"older's inequalities. Therefore \eqref{eq:apriori} and \eqref{eq:localbounds} hold with $uf(u)$ replaced by $g(u)\cdot u$ and $u^2$ by $\abs u^2$. If $N\le4$, the conclusion follows as in the proof of \cref{prop:core}.

\noindent\emph{Weighted integrability.} If $N>4$, the proof of \cref{prop:weighted} shows that \eqref{eq:completeWeighted} holds with $z=0$ and with $uf(u)$ replaced by $g(u)\cdot u$, and $\int\abs x^{4-N}G(u)\,dx<\infty$ by \eqref{eq:g2} and \cref{lem:sysalgebra}(ii).

\noindent\emph{The local Rellich identity.} Let $X\in C^2_c(\RN;\RN)$. We multiply the $k$-th equation of \eqref{eq:sysproblem} by $X\cdot\nabla u_k$, and we sum over $k$. We have $\sum_k\Delta u_k\,X\cdot\nabla\Delta u_k=\frac12X\cdot\nabla\abs{\Delta u}^2$ and, by \cref{lem:sysalgebra}(i), $\sum_k\int g_k(u)\,X\cdot\nabla u_k=-\int\operatorname{div}X\,G(u)$. Arguing as in the proof of \cref{lem:stress} we get
\begin{equation}\label{eq:sysstress}
\int\Big[\sum_{k=1}^M\Big(2\Delta u_k\sum_{i,j}(\partial_iX_j)\,\partial_{ij}u_k+\Delta u_k\,\Delta X\cdot\nabla u_k\Big)-(\operatorname{div}X)\Big(\frac12\abs{\Delta u}^2+G(u)\Big)\Big]dx=0 .
\end{equation}
The quadratic part of \eqref{eq:sysstress} is the sum of the quadratic parts of \eqref{eq:stressIdentity} for $u_1,\dots,u_M$.

\noindent\emph{Passage to the limit.} We apply \eqref{eq:sysstress} with $X=(1-\varphi_\varepsilon)\varphi_RX_0$, as in the proof of \cref{lem:weightedRellich}. The pointwise identity \eqref{eq:pointwiseRellich} holds with every product $\Delta u\,\mathcal Lu$ replaced by $\sum_k\Delta u_k\,\mathcal Lu_k$ and $F(u)$ by $G(u)$. The cutoff errors are bounded as in \eqref{eq:rellichOuterError}, with $G(u)$ in place of $F(u)$. By letting $\varepsilon\to0$ and $R\to+\infty$ we obtain
\begin{equation}\label{eq:sysdecisive}
2(N-4)\mathcal J+4\int_{\RN}\abs x^{4-N}G(u)\,dx=0,\qquad
\mathcal J\decl \sum_{k=1}^M\int_{\RN}\abs x^{4-N}\Delta u_k\Big(\partial_{rr}u_k+\frac2{\abs x}\partial_ru_k\Big)dx .
\end{equation}

\noindent\emph{Positivity.} We have $\mathcal J=\sum_k\mathcal J_k$, where $\mathcal J_k$ is the integral \eqref{eq:definitionJ} computed for $u_k$. Since $\abs{D^2u_k}\le\abs{D^2u}$ and $\abs{\nabla u_k}\le\abs{\nabla u}$, \cref{lem:cylinder} applies to each $u_k$, and $\mathcal J\ge0$. Therefore both terms in \eqref{eq:sysdecisive} vanish, and \cref{lem:sysalgebra}(ii) gives $\int\abs x^{4-N}\abs u^{q+1}dx=0$, that is $u\equiv0$.
\end{proof}

\begin{proof}[Proof of \cref{teo:sysdistributional}]
We take $c_g=1$, and we follow Section~\ref{sec:distributional}, with $p\decl q+1$. By \eqref{eq:g1} and the Cauchy--Schwarz inequality, $\abs{g(z)}\ge\abs z^q$, so that $u\in L^p_{\mathrm{loc}}$. In \cref{dist:lem:energy} we mollify each component, we test the $j$-th mollified equation with $\chi^4u_{j,\varepsilon}$, where $u_{j,\varepsilon}\decl u_j*\rho_\varepsilon$, and we sum over $j$. Then \eqref{dist:eq:uniform} holds with the same norms, and the weak equation \eqref{dist:eq:weak} holds for $\R^M$-valued test functions, with scalar products in $\R^M$. In \cref{dist:lem:stationary} we use that $G(z)+\frac\lambda2\abs z^2$ is convex on $\R^M$, by \eqref{eq:g3}, and that its gradient is $g(z)+\lambda z$, by \eqref{eq:g0}. Hence $G(z+\xi)-G(z)\ge g(z)\cdot\xi-\frac\lambda2\abs\xi^2$ for $z,\xi\in\R^M$, and, with $\xi=-z$, $0\le G(z)\le g(z)\cdot z+\frac\lambda2\abs z^2$, by \cref{lem:sysalgebra}(ii); in particular $G(u)\in L^1_{\mathrm{loc}}$. If $\lambda=0$, this inequality is \eqref{eq:g2} with $C_G=1$. If $\lambda>0$, then \eqref{eq:g2} is assumed. Inequality \eqref{dist:eq:poincare} holds for each component $\zeta_j$, and hence for $\zeta$. Together with \eqref{dist:eq:weak}, tested with $\zeta$, this gives, as in Step~1 of that proof, for $\zeta$ supported in a ball of radius $r$, with $r$ as in the proof of \cref{dist:lem:stationary},
$$\mathcal E(u+\zeta)-\mathcal E(u)\ge\int\Delta u\cdot\Delta\zeta+\int g(u)\cdot\zeta=0,\qquad
\mathcal E(v)\decl \int\Big(\frac12\abs{\Delta v}^2+G(v)\Big).$$
The domain variations $u\circ\Phi_s$ are computed as in the real case, since $\abs{\Delta v}^2=\sum_j(\Delta v_j)^2$, and they give \eqref{eq:sysstress} for every $X$ supported in a ball of radius $r$, and then, by Step~6 of that proof, for every $X\in C^\infty_c(\RN;\RN)$. The local estimates are obtained as in the proof of \cref{teo:systems}, from \eqref{dist:eq:weak} tested with $u\varphi_R^k(\cdot-z)$. If $N\le4$ they give $u=0$ almost everywhere. If $N>4$, the proof of \cref{prop:weighted} uses only the local estimates and Tonelli's theorem, and it gives an admissible centre $z$, at which $\int\abs{x-z}^{4-N}G(u)\,dx<\infty$ by \eqref{eq:g2} and \cref{lem:sysalgebra}(ii); the reduction to the origin uses only the invariance under translations. Then the passage to the limit of the proof of \cref{lem:weightedRellich} gives \eqref{eq:sysdecisive}, and the positivity of $\mathcal J$ follows by applying \cref{lem:cylinder} to $u_1,\dots,u_M$. Hence $u=0$ almost everywhere.
\end{proof}

\end{document}